\documentclass[reqno]{amsart}

\usepackage{amsfonts}
\usepackage{amsmath}
\usepackage{amssymb}

\usepackage{graphicx,color}
\usepackage{enumitem}
\usepackage{fullpage}

\allowdisplaybreaks

\usepackage[pagebackref]{hyperref}

\numberwithin{equation}{section}

\newtheorem{theorem}{Theorem}[section]
\newtheorem{lemma}[theorem]{Lemma}
\newtheorem{proposition}[theorem]{Proposition}
\newtheorem{corollary}[theorem]{Corollary}
\newtheorem*{hypo}{Hypothesis A}

\theoremstyle{definition}
\newtheorem{remark}[theorem]{Remark}

\DeclareMathOperator{\re}{Re}
\DeclareMathOperator{\im}{Im}

\hypersetup{colorlinks=true,linkcolor=red}
\hypersetup{colorlinks,
linkcolor=royalblue,
filecolor=darkgreen,
urlcolor=royalblue,
citecolor=royalblue
}

\definecolor{orange}{rgb}{0.995, 0.75, 0.35}
\definecolor{purple}{rgb}{0.7, 0.2, 0.5}
\definecolor{royalblue}{rgb}{0.2, 0.7, 0.8}
\definecolor{darkgreen}{rgb}{0.2,0.725,0.25} 

\numberwithin{equation}{section}

\newcommand{\be}{\begin{equation}}
\newcommand{\ee}{\end{equation}} 

\newcommand{\bea}{\begin{align*}}
\newcommand{\ena}{\end{align*}} 

\newcommand{\norm}[1]{\left\| #1\right\|}

\definecolor{orange}{rgb}{0.995, 0.75, 0.35}
\definecolor{purple}{rgb}{0.7, 0.2, 0.5}
\definecolor{royalblue}{rgb}{0.2, 0.7, 0.8}
\definecolor{darkgreen}{rgb}{0.2,0.725,0.25} 

\definecolor{orange}{rgb}{0.995, 0.75, 0.35}
\definecolor{purple}{rgb}{0.7, 0.2, 0.5}
\definecolor{royalblue}{rgb}{0.2, 0.7, 0.8}
\definecolor{darkgreen}{rgb}{0.2,0.725,0.25} 

\def\al{\alpha}
\def\de{\delta}

\def\veps{\varepsilon}
\def\vphi{\varphi}
\def\lam{\lambda}

\def\De{\Delta}

\def\cH{\mathcal{H}}

\def\pa{\partial}

\newcommand{\inv}{^{-1}}
\newcommand{\td}{\tilde}

\def\cG{\mathcal{G}}

\def\cH{\mathcal{H}}

\def\td{\tilde}

\newcommand{\R}{\mathbb{R}}

\begin{document}

\title[Rotational NLS with damping]
{Rotational nonlinear Schr\"odinger equation with damping}

\author[Raiba  Chowdhury]{Raiba Chowdhury}

\author[Yi Hu]{Yi Hu}
\email{yihu@georgiasouthern.edu}

\author[Shijun Zheng]{Shijun Zheng}
\email{szheng@georgiasouthern.edu}
\address{Department of Mathematical Sciences,
Georgia Southern University,
Statesboro,
Georgia 30460}

\maketitle

\begin{abstract}
We prove a dichotomy theorem on the global existence versus blowup 
for the $L^2$-critical damped nonlinear Schr\"odinger equation with a Stark potential and a rotational angular momentum. 
This extends similar results of Darwich (2011) and Hu, Lee and Zheng (2024), 
where the angular momentum term is zero.  
Moreover, we obtain blowup rates for the $L^2$-gradient 
and the $L^r$ norm of the blowup solution.
The proof requires a generalized Avron-Herbst formula, the $\mathcal{G}$-transform that we derive to deal with both the linear potential 
and the angular momentum in particular. 
We further show a mass concentration property holds in a spatio-temporal region 
$\{ |x-x_0|\le w(t)\}$, where
$w(t)=(T-t)^{\frac12}(\log |\log (T-t)|)^{-\frac12+\varepsilon}$ as $t$ approaches to $T=T_{\max}$, the maximal forward time of existence. 
In superconductivity physics, this damped NLS model describes the macroscopic superconducting wave function behaviors in the presence of  an external magnetic field.


\end{abstract}


\section{Introduction}

The damping effect on dispersive evolution PDEs has been studied quite   extensively in physics and mathematics literature. 
In this article,
we consider the following linearly damped rotational nonlinear Schr\"odinger equation
(RNLS)
with a Stark potential
	\begin{align}\label{eq:dnls_V_A}
	\begin{cases}
	i u_t = - \Delta u + (E \cdot x) u - |u|^{p - 1} u + i A \cdot \nabla u - i a u, \\
	u(0) = u_0\,
	\end{cases}
	\end{align}
which arises in dissipative rotating condensed boson gas,  
superconductivity 
 as well as in complex Ginzburg-Landau systems \cite{BaoDuZh06_RBEC_damp,BarenghiDonn2001Qvortex-superfluid, Crasovan:2000,Fetter09rotBEC,ShiWang26Rot-GL}.
This equation is fundamental for understanding various complex wave phenomena, such as the propagation of optical pulses in nonlinear media, the behavior of plasma waves in magnetized environments 
\cite{Saker24damp}.
The damping term represents linear optical absorption and scattering losses along the kerr medium in optics, 
while 
in supercondutors,  
the relaxation of the order parameter and energy dissipation caused by the motion of magnetic flux vortices through the superconducting material.

In addition to optics, plasma, BEC superfluidity,  
where the damping effect helps dissipation or relaxation for the dispersion system, 
 causing the condensate's total mass and energy to decay over time \cite{BaoDuZh06_RBEC_damp}. 
Early literature in physics where damping or dissipation of wave field for NLS with $V$ can be found in \cite{Schuch1983,
 SchuChungHart_1984}. 

In \eqref{eq:dnls_V_A},
$u = u(t, x)$ denotes a complex-valued wave function on $\mathbb{R}^{1 + n}$
($n \geq 2$),
$E = (E_1, \cdots, E_n)$ is a nonzero vector in $\mathbb{R}^n$ and $V_E(x):=E \cdot x$ represents the Stark potential. In the angular momentum term $L_Au :=iA\cdot\nabla u$,  we let
$A = Mx$, where $M$ is a real skew-symmetric  matrix so that it generates a  rotation in the sense that $e^{tM}$ is an orthogonal matrix with $e^{tA\cdot\nabla}f(x)=f(e^{tM}x)$.
The damping term  $i a u$ is imposed to the system with damping coefficient $a > 0$.
In general,
the nonlinear term has the power $p$ within the interval $\left( 1, \, 1 + {4}/{(n - 2)} \right)$.
The energy space for (\ref{eq:dnls_V_A}) is the weighted Sobolev space
$\mathcal{H}^1 := \{ \phi \in H^1: |x| \phi \in L^2 \}$
endowed with the norm
$\| u \|_{\mathcal{H}^1} := \| \nabla u \|_{2}+\Vert u\Vert_2 + \| x u \|_{2}$,
here $H^1=H^1(\mathbb{R}^n)$ is the usual Sobolev space on $\R^n$.

The operator $H_E: = -\Delta + E \cdot x$ arises in the study of hydrogen model
in connection with the resonance phenomenon associated with quasi-stationary states \cite{GraGre78, Harr07}.
 $H_E$ is essentially selfadjoint in $C_0^\infty(\mathbb{R}^n)$,
which has absolutely continuous spectrum $\mathbb{R} = (-\infty, \infty)$.
In physics,
the presence of the Stark potential has a resonance effect such that it shifts the discrete energies of the hydrogen atom into resonances
(pseudo-eigenvalues)
via the hamiltonian $H_{Z, E} = - \De - \frac{Z}{|x|} + E \cdot x$,
where $Z \ge 0$ is the atomic number.
This distinguishes from the  case of the harmonic oscillator $|x|^2$ where $- \De + |x|^2$ admits purely discrete eigenvalues, while $H_{Z,E}$ admits weaker decaying ``bound state'',
and so $V_E: = E \cdot x$  is also called the spatially damped oscillator.



If $E = 0$,
$M = 0$,
and $a = 0$,
then equation \eqref{eq:dnls_V_A} becomes the standard NLS
	\begin{align}\label{eq:nls}
	i v_t = - \Delta v - |v|^{p - 1} v, \qquad
	v(0) = u_0.
	\end{align}
The well-posedness and blowup for (\ref{eq:nls}) have been studied extensively in the $H^1$-subcritical and $H^1$-critical cases
(see e.g. \cite{Cazenave2003,tao2006nonlinear}).
We have the following conserved quantities
	\begin{alignat}{9}
	&\text{(Mass)} & \mathcal{M}(v) &:= \| v \|_{L^2}^2, \label{eq:mass} \\
	&\text{(Energy)}	& \mathcal{E}_0(v) &:= \| \nabla v \|_{L^2}^2
	- \frac{2}{p + 1} \| v \|_{L^{p + 1}}^{p + 1}, \label{eq:energy} \\
	&\text{(Momentum)} & \qquad \mathcal{P}(v) &:= \im \left( \int_{\mathbb{R}^n} \overline{v} \nabla v dx \right). \label{eq:momentum}
	\end{alignat}

Let $p = 1 + \frac{4}{n}$ and
 let $Q$ be the unique positive and spherically symmetric solution to the elliptic problem
(\cite{Kwong1989Uniqueness})
	\begin{align}
	- Q = - \Delta Q - |Q|^\frac{4}{n} Q\,.\label{eQ:profile}
	\end{align}
In  \cite{Weinstein1983NLS}, Weinstein  showed that $\| Q \|_{L^2}^2$ is the minimal mass for blowup phenomenon of equation \eqref{eq:nls} in $H^1$,
i.e.,
for $\| u_0 \|_{L^2} < \| Q \|_{L^2}$,
the solution is global in $H^1$,
while for any $c \geq \| Q \|_{L^2}$,
there exists a $u_0 \in H^1$ with $\| u_0 \|_{L^2} = c$ such that the solution blows up in finite time. 
When the initial data is slightly above the ground state,
Merle and Rapha\"el
(\cite{MerleRaphael2005, MerleRaphael2005Profiles})
proved the existence of blowup solutions with  $\log$-$\log$ blowup rate,
under the spectral hypothesis for certain linearized operators,
i.e.,
there exists a small universal constant $\alpha^* > 0$ such that for $u_0 \in B_{\alpha^*}$ with negative energy,
the solution $v$ blows up as $t \rightarrow T=T_{\max}$ with the speed
(called ``log-log law'')
	\begin{align}\label{eq:loglog_speed}
	\| \nabla v(t) \|_{L^2}
	\approx \left( \frac{\log \left| \log \left( T - t \right) \right|}{T - t} \right)^\frac{1}{2},
	\end{align}
where
	\begin{align*}
	B_{\alpha}
	:= \left\{ \phi \in H^1:
	\| Q \|_{L^2}
	< \| \phi \|_{L^2}
	< \| Q \|_{L^2} + \alpha \right\}.
	\end{align*}
This log-log regime is also known to be stable in $H^1$.

Darwich \cite{Darwich2012Blowup} studied the damped NLS
	\begin{align}\label{eq:dnls}
	\begin{cases}
	i \varphi_t = - \Delta \varphi - |\varphi|^{p - 1} \varphi - i a \varphi, \\
	\varphi(0) = u_0
	\end{cases}
	\end{align}
in the $L^2$-critical case $p = 1 + \frac{4}{n}$ when $n = 1, 2, 3, 4$.
Owing to the damping term $-i a \varphi$,
the dynamics of the solution behaves differently from that of the standard NLS.
The mass $\mathcal{M}(\varphi)$,
energy $\mathcal{E}_0(\varphi)$,
and momentum $\mathcal{P}(\varphi)$ are not conserved quantities.
Darwich proved that 
there are global solutions when the initial values are no more than $\| Q \|_{L^2}$,
and the solutions blow up in finite time in the log-log regime for some $u_0 \in B_{\alpha_0}$ with any prescribed small positive $\alpha_0$,
see Theorem \ref{thm:dnls_threshhold}.

It is of interest to consider the damping model in the presence of a potential for both physical and mathematical reasons. 
Such endeavor was made in \cite{Hu2024DampedNLS}, where 
the authors prove the $\log$-$\log$ law in the presence of a Stark potential $V_E$.  
In that paper, the Avron-Herbst formula was applied so one can convert solutions of (\ref{eq:nls})
to the solutions of (\ref{eq:dnls_V_A}) where $A$ is absent ($A=0$). 

Inspired by the previous work,
we continue to investigate the problem in the magnetic setting, where $A=Mx$ generates an angular momentum in addition. 
We prove the dichotomy theorem for global existence versus  the $\log$-$\log$ blowup
for the damped NLS with an angular momentum in \eqref{eq:dnls_V_A}. 
Our main theorem is stated as follows.

\begin{theorem}\label{thm:dnls_V_A_threshhold}
Let $p = 1 + \frac{4}{n}$ in Equation \eqref{eq:dnls_V_A}. Suppose
$u_0 \in \mathcal{H}^1(\mathbb{R}^n)$ for $1 \leq n \leq 4$.
	\begin{enumerate}[label = \textup{(\roman*)}]
	\item If $\| u_0 \|_{L^2} \leq \| Q \|_{L^2}$,
	then the solution $u$ of (\ref{eq:dnls_V_A}) is global in time.
	
	\item There is a small $\alpha_0 > 0$ such that for every $\alpha \in (0, \alpha_0)$,
	there exists a $u_0 \in \mathcal{H}^1$ with $\| u_0 \|_{L^2} = \| Q \|_{L^2} + \alpha$
	and the corresponding solution $u$ blows up at $T_{\max} < \infty$ with the log-log speed \eqref{eq:loglog_speed}.
	\end{enumerate}
\end{theorem}

The main theorem shows the structural stability for NLS type evolution system concerning the log-log law when 
the system is under the perturbation of some electromagnetic potential. In addition, in Theorem \ref{th:Lebesgue}
we obtain the $L^r$-scale bounds for the blowup solutions of (\ref{eq:dnls_V_A}) constructed in the second part of the main theorem.  
In particular, we show that
\begin{equation*}
\norm{u(t)}_{L^\infty}\ge 
c\left(\frac{\log|\log(T_*-t)|}{T_*-t}\right)^{n/4}\,.
\end{equation*}

The proof of Theorem \ref{thm:dnls_V_A_threshhold} relies on a generalized Avron-Herbst transform
(see Proposition \ref{prop:gen_ah}) and Darwich's result in Theorem \ref{thm:dnls_threshhold}.
The original Avron-Herbst formula,
introduced in \cite{AvronHerbst1977},
works for (\ref{eq:dnls_V_A}) if $V=V_E$ and $A=0$,
see \cite{Hu2024DampedNLS},
but fails in the case $A\ne 0$. 
The generalized Avron-Herbst formula is designed to treat the Stark potential and the rotation simultaneously,
so one needs to incorporate the matrix $M$ in the transform.
The technical novelty is that
we use a Galilean type ansatz for (\ref{eq:dnls_V_A}) to obtain the $\mathcal{G}$-transform as in Proposition \ref{prop:gen_ah} by solving a system of ODEs  that involves both $E$ and $M$, see (\ref{ODE:AV}) in Section \ref{s:G-AH}.

We wish to mention that for the standard $L^2$-critical NLS \eqref{eq:nls} ($p=1+4/n$),
there exist minimal mass blowup solutions at $\| u_0 \|_{L^2} = \| Q \|_{L^2}$.
Indeed,
Merle \cite{Merle1993Duke} showed that up to scaling and phase invariance,
the only minimal mass blowup solutions are obtained from pseudo-conformal transform of $e^{it}Q$ and they all have blowup rate $(T_{\max} - t)^{-1}$.
However,
with the existence of damping,
$\| u_0 \|_{L^2} = \| Q \|_{L^2}$ will lead to a global solution to equation \eqref{eq:dnls_V_A}.
This will be a corollary of the following theorem concerning limiting behaviors of blowup solutions for (\ref{eq:dnls_V_A}).

\begin{theorem}[Mass concentration]\label{thm:limiting_profile} 
Let $p=1+4/n$, $n\ge 1$.
Suppose  the solution $u$ of \eqref{eq:dnls_V_A} blows up at finite time $T_{\max} < \infty$,
i.e. $\| \nabla u(t) \|_{L^2} \rightarrow \infty$ as $t \rightarrow T_{\max}$.
Then for any function $w(t)$ satisfying $w(t) \| \nabla u(t) \|_{L^2} \rightarrow \infty$ as $t \rightarrow T_{\max}$,
there exists a function $x(t) \in \mathbb{R}^n$ such that
(up to a subsequence)
	\begin{align}
	\liminf_{t \rightarrow T_{\max}} \| u(t) \|_{L^2 \left( |x - x(t)| < w(t) \right)}
	\geq \| Q \|_{L^2}.   \label{e:mass-concentration}
	\end{align}
\end{theorem}
This result allows to obtain the mass concentration in a region 
$\{ |x - x(t)| < w(t)\}$, with 
$w(t)=(T_{\max}- t)^\frac{1}{2} 
\left(\log \left| \log \left( T_{\max} - t \right) \right|\right)^{-\frac12+\varepsilon}$ for arbitrary $\varepsilon\in (0,\frac12)$,
which is narrower than the canonical blowup region $\{|x-x(t)|\le (T-t)^{\frac12}\}$, see Corollary \ref{cor:proof_a}.


In a sequel to this article,  
 we plan to  examine the threshold dynamical behaviors  
regarding %
 NLS with nonlinear damping in an electromagnetic field.
 Presently our method does not seem to cover the case where $V_E$ is substituted with a quadratic potential. 
Also, we would like to mention that recently, the blowup rate problem for $L^2$-supercritical NLS in magnetic fields has  been studied in e.g. \cite{Li25AB,HLZ2021universal}. 

The remaining part of the article is organized as follows. In Section \ref{s:prelimin}, we provide the local wellposedness theory for the damped RNLS (\ref{eq:dnls_V_A}), along with its ``non-conservation laws'' for the energy, mass and momentum. 
In Section \ref{s:G-AH}, 
we derive  the $\mathcal{G}$-transform in Proposition \ref{prop:gen_ah}.
In Section \ref{s:proof-loglog}, we apply the $\mathcal{G}$-transform to prove Theorem \ref{thm:dnls_V_A_threshhold}.  In Section \ref{s:L2concentration}, we give a proof of the mass-concentration property 
in Theorem \ref{thm:limiting_profile}
in a general setting, which might have independent technical interest.   
 Finally, in Section  \ref{s:Lebesgue}, we further \mbox{establish} two-sided estimates on the blowup rate in the Lebesgue norms for the blowup solutions in part (ii) of Theorem \ref{thm:dnls_V_A_threshhold}.  

\section{Preliminaries}\label{s:prelimin}
In this section, we first give a brief review of the local theory for the damped NLS (\ref{eq:main}) in a general electromagnetic field under Hypothesis A. 
Namely, we state and outline the proof of Proposition \ref{th:lwp:AV} for the following magnetic NLS (mNLS)
\begin{equation}\label{eq:main}
i u_t = H_{A,V}u-|u|^{p-1}u-i a u,\qquad u(0)=u_0.
\end{equation}
where $H_{A,V}:=-(\nabla-\frac{i}{2}A)^2+V=-\Delta+iA\cdot\nabla+\frac{i}{2}(\nabla\!\cdot\! A)+\frac{|A|^2}{4}+V$. 
Then we show some basic identities involving the mass, energy and angular momentum that will be useful in the proof of Theorem \ref{thm:dnls_V_A_threshhold} 
on the $\log$-$\log$ law
as well as the concentration behavior near blowup time given in Theorem \ref{thm:limiting_profile}. 

\subsection{Local theory for (\ref{eq:main})}
\label{ss:lwp:AV}
The local wellposedness exists for (\ref{eq:main}),
which can be proved as in \cite{Cazenave2003, DeB1991,Zheng2012a}. 
It follows from the local in time Strichartz estimates and commutativity 
relations between 
the operators $x, \nabla$
and the propagator $U(t)=e^{-iH_{A,V}}$.
More generally, the local theory also holds for NLS with time-dependent unbounded  potentials $(A,V)$
of polynomial growth 
\cite{ichinose2020notes}. 
Our hypothesis on $(A,V)$ is the following.

\begin{hypo}
\label{hy:AV}   
\begin{enumerate}
[label=\textup{(\alph*)}]
\item (sub-linear) $A=(A_j)_1^n\in C^\infty(\R^n;\R^n)$ 
and $\pa^\al A_j$, $1\le j\le n$ are bounded for all $|\al|\ge 1$.  
\item (sub-quadratic) $V\in C^\infty(\R^n;\R)$ and $\partial^\alpha V$ is bounded for all $|\alpha|\ge 2$.
\end{enumerate}
In addition,
the magnetic field
$B=(B_{jk})$,  $B_{jk}=\partial_jA_k-\partial_kA_j$ is bounded together
with all its derivatives
satisfying 
$|\pa^\al B(x)|\le C (1+|x|)^{-\veps}$ for some $\varepsilon>0$ and all $|\al|\ge 1$.
\end{hypo}


Under the hypothesis above, we have, in view of
\cite{Yajima_1991,DeB1991,Zheng2012a},
the
 short-time dispersive and Strichartz estimates for $U(t)$. 
 There exist positive constants $\delta$ and $C_n$ such that
the dispersive estimate holds true
\[
\norm{e^{-itH}f}_{L^\infty}\le C_n\,|t|^{-n/2}\norm{f}_{L^1},\qquad 0<|t|\le\delta .
\]
Moreover, the following Strichartz estimates holds.
If $u$ solves 
$(i\pa_t-H_{A,V})u=F$ on the time interval $I=[0,\de)$, then
\begin{align}
  \Vert u(t,\cdot)\Vert_{L^{q}(I,(\Sigma^{1,r})}
\le&\, 
C\Vert u_0\Vert_2+ C\Vert  F(t,\cdot)\Vert_{L^{\td{q}'}(I, \Sigma^{1,\td{r}'})}\,. \end{align}
Here $(q,r), (\td{q},\td{r})$ are any admissible pairs;  $q'$ denotes the H\"older conjugate of $q$.
Recall from e.g., \cite{Cazenave2003} 
that $(q,r)$
is called an \emph{admissible pair} provided 
$q,r\ge 2$, $(q,r,n)\neq (2,\infty,2)$ satisfy
\begin{equation}
  \label{qr:Strich} 
\frac1q=\frac n2\Big(\frac12-\frac1r\Big).
\end{equation}
The function spaces
$\Sigma=\cH^1$ and
\begin{equation*}
 \Sigma^{1,r} 
 :=\{u\in L^r:\nabla u\in L^r, |x|u\in L^r \},
 \end{equation*}
 whose norm is given by 
$\norm{u}_{\Sigma^{1,r}}=\norm{\nabla u}_r+\norm{u}_r+ \norm{xu}_r$ for $r\ge 1$. 


\begin{proposition}
\label{th:lwp:AV}
Let $(A,V)$ satisfy Hypothesis A. 
Let $a>0$ and $1<p\le1+4/(n-2)_+$. For every $u_0\in\Sigma$ there are $T=T(\norm{u_0}_\Sigma)>0$ and a unique $u\in C([0,T],\Sigma)$
solving \eqref{eq:main} in the sense of Duhamel integral (\ref{u(t):duhamel}). Moreover,
\begin{enumerate}
[label=\textup{(\roman*)}]
\item (blow-up alternative)  $u$ extends to a maximal solution on $[0,T_*)$;
and if $T_*<\infty$ then
$\norm{u(t)}_\Sigma\to\infty$ as $t\uparrow T_*$, with a lower bound on the rate 
$\norm{u(t)}_\Sigma\gtrsim\,(T_*-t)^{-\frac{p+1}{2(p-1)}+\frac{n}{4}}$;
\item (Lipschitz dependence) the flow map $u_0\mapsto u$ is Lipschitz from $\Sigma$ into $L^\infty_tL^2_x\cap L^q_tL^r_x$ on short time intervals.
\end{enumerate}
\end{proposition}


The proof of the proposition is a standard fixed point argument based on the Duhamel integral
that is equivalent with (\ref{eq:main})
\begin{align}\label{u(t):duhamel}
&  u(t)= U(t)u_0-i \int_0^t U(t-s)F(u(s))ds,
\end{align}
where $F(u)=-|u|^{p-1} u -ia u$,
see  \cite{Zheng2012a,
HLZ2021universal} for more details.

\subsection{Energy, mass and momentum for (\ref{eq:dnls_V_A})}
\label{ss:EMP}
The energy associated to the damped RNLS \eqref{eq:dnls_V_A} is given by
	\begin{align*}
	\mathcal{E}_{A,V}(u)
	:= \int_{\mathbb{R}^n} \left( |\nabla u|^2
	+ (E \cdot x) |u|^2
	- \frac{2}{p + 1} |u|^{p + 1}
	+ i \overline{u} A \cdot \nabla u \right) dx
	\end{align*}
where $A=Mx$, $M^T=-M$.
For (\ref{eq:dnls_V_A}), the mass $\mathcal{M}(u)$ and the momentum $\mathcal{P}(u)$ are given as (\ref{eq:mass}) and (\ref{eq:momentum}) respectively; 
 the angular momentum is given by
	\begin{align*}
	\mathcal{L}_A(u)
	:= \int_{\mathbb{R}^n} i \overline{u} A \cdot \nabla u\, dx.
	\end{align*}

Throughout this article we assume
 $u(t)=u(t,\cdot)$
is the unique solution on the lifespan $[0,T)$, $T=T_*=T_{\max}$.
The dissipation-dispersion system
\eqref{eq:dnls_V_A}
is non-hamiltonian, where the mass,
energy,
momentum are no longer conserved.
We need the following 
identities that will help determine 
their behaviors on the interval of existence $[0, T)$.

\begin{proposition}
\label{p:MEPL}
Let $u$ be a solution to equation \eqref{eq:dnls_V_A} on $[0, T)$. We have
	\begin{align}
	\mathcal{M}(u)
	&= e^{- 2 a t} \mathcal{M}(u_0), \label{eq:mass_decay} \\
	\frac{d}{dt} \mathcal{E}_{A,V}(u)
	&= - 2a \int_{\mathbb{R}^n}
	\Big( |\nabla u|^2
	+ (E \cdot x) |u|^2
	- |u|^{p + 1}
	+ i \overline{u} A \cdot \nabla u \Big) dx, \label{eq:energy_decay} \\
	\mathcal{P}(u)
	&= e^{-2at} \left( - \mathcal{M}(u_0) \int_0^t e^{-sM} E ds
	+ e^{- tM} \mathcal{P}(u_0) \right), \label{eq:momentum_decay} \\
	\frac{d}{dt} \mathcal{L}_{A}(u)
	&= - \int_{\mathbb{R}^n} \Big( (ME) \cdot x |u|^2
	+ 2a\, i \overline{u} A \cdot \nabla u \Big) dx,\label{eq:angular_momentum_decay}
	\end{align}
where the angular momentum $\mathcal{L}_A(u)$ is a real-valued.
\end{proposition}

\begin{proof}
First, we note that 
$\mathcal{L}_A(u)$ is real.
In fact, since
	\begin{align*}
	\mathcal{L}_A(u)
	= - \int_{\mathbb{R}^n} \nabla \cdot \Big( i \overline{u} A \Big) u 
	= - \int_{\mathbb{R}^n} i \nabla \overline{u} \cdot A u 
	- \int_{\mathbb{R}^n} i \overline{u} \nabla \cdot A u 
	= \overline{\mathcal{L}_A(u)}
	- \int_{\mathbb{R}^n} i \nabla \cdot A |u|^2 
	\end{align*}
and $\nabla \cdot A = \textup{tr}(M) = 0$,
it follows that the imaginary part of $\mathcal{L}_A(u)$ is zero.

To verify equality \eqref{eq:mass_decay},
we multiply both sides of equation \eqref{eq:dnls_V_A} by $\overline{u}$,
integrate them on $x$,
and take the imaginary parts to obtain
	\begin{align*}
	\im \int i u_t \overline{u} 
	&= \im \left( - \int \overline{u} \Delta u 
	+ \int (E \cdot x) u \overline{u} 
	- \int |u|^{p - 1} u \overline{u} 
	+ i\int \overline{u} A \cdot \nabla u 
	- i a \int u \overline{u}  \right).
	\end{align*}
The LHS of the above equation is $\frac{1}{2} \frac{d}{dt} \big( \|u\|_{2}^2 \big)$.
On the RHS,
the first three integrals are all real-valued so their imaginary parts are zeros,
the fourth term is the angular momentum so it is also real,
and the last term is purely imaginary.
Hence we arrive at the initial value problem
	\begin{align*}
	\frac{d}{dt} \| u(t) \|_{L^2}^2
	= - 2 a \| u(t) \|_{L^2}^2, \qquad
	\| u(0) \|_{L^2}
	= \| u_0 \|_{L^2},
	\end{align*}
whose solution yields equality \eqref{eq:mass_decay}.
The other identities can be obtained similarly.
\end{proof}

\begin{remark} 
From Proposition \ref{p:MEPL}
one can derive the relations between 
$\mathcal{E}_{A,V}(u)$ and $\mathcal{E}_{A,V}(u_0)$. Indeed, 
equation \eqref{eq:energy_decay} can be rewritten as
	\begin{align*}
	\frac{d}{dt} \mathcal{E}_{A,V}(u)
	= - 2a \mathcal{E}_{ A,V}(u)
	+ \frac{2a (p - 1)}{p + 1} \| u \|_{L^{p + 1}}^{p + 1},
	\end{align*}
so
	\begin{align*}
	\mathcal{E}_{A,V}(u)
	= e^{- 2at} \mathcal{E}_{A,V}(u_0)
	+ \frac{2a (p - 1)}{p + 1} \int_0^t e^{- 2a (t - s)} \| u(s,\cdot) \|_{L^{p + 1}}^{p + 1} ds.
	\end{align*}
Similarly,
equation \eqref{eq:angular_momentum_decay} is equivalent to
	\begin{align*}
	\frac{d}{dt} \mathcal{L}_{A}(u)
	= - 2a \mathcal{L}_{A}(u)
	- \int_{\mathbb{R}^n} (ME) \cdot x |u|^2 dx,
	\end{align*}
which yields
	\begin{align*}
	\mathcal{L}_{A}(u)
	= e^{- 2at} \mathcal{L}_{A}(u_0)
	- \int_0^t \int_{\mathbb{R}^n} e^{- 2a(t - s)} (ME) \cdot x |u(s,x)|^2 dx ds.
	\end{align*}
\end{remark}

\begin{remark}\label{re:mass_decay}
From  \eqref{eq:mass_decay}--\eqref{eq:angular_momentum_decay},
we can see that the damping term affects all four quantities.
The Stark potential and rotation affect the dynamics of the latter three but not $\mathcal{M}(u)$.
Indeed,
equality \eqref{eq:mass_decay} also holds when $E = 0$ and $M = 0$ in equation \eqref{eq:dnls_V_A},
and this fact will later be used in the proof of Theorem \ref{thm:dnls_V_A_threshhold}.

If only the rotation term is present and 
$a=E = 0$,
then $\mathcal{M}(u)$,
$\mathcal{E}_{A,0}(u)$,
and $\mathcal{L}_{A}(u)$ are conserved,
but $\mathcal{P}(u)$ is not.
In this case,
equation \eqref{eq:momentum_decay} becomes $\mathcal{P}(u) = e^{- tM} \mathcal{P}(u_0)$,
indicating that the momentum is a rotation of $\mathcal{P}(u_0)$, multi-periodic in time.
\end{remark}

\subsection{Darwich's  theorem for NLS with damping}
\label{ss:darwich}

The dichotomy result in \cite[Theorem 1.1]{Darwich2012Blowup} for damped NLS (\ref{eq:dnls}) 
is as follows.

\begin{theorem}[\cite{Darwich2012Blowup}]\label{thm:dnls_threshhold}
Let $u_0 \in H^1(\mathbb{R}^n)$ with $n = 1, 2, 3, 4$.
	\begin{enumerate}
	\item If $\| u_0 \|_{L^2} \leq \| Q \|_{L^2}$,
	then the solution to equation \eqref{eq:dnls} is global in $H^1$.
	
	\item There exists a $\delta_0 > 0$ such that,
	for all $a > 0$ and $\delta \in (0, \delta_0)$,
	there exists a $u_0 \in H^1$ with $\| u_0 \|_{L^2} = \| Q \|_{L^2} + \delta$,
	such that the solution to equation \eqref{eq:dnls} blows up in finite time in the log-log regime.
	\end{enumerate}
\end{theorem}

\begin{remark}
\label{rem:Sigma:stable}
Darwich's result continue to hold if replacing $H^1$ with $\Sigma$.
Moreover,  the log-log regime
is stable by small perturbations in $\Sigma$ and the solutions blows up in finite time with the
log-log speed (\ref{eq:loglog_speed}).
The restriction on the dimension $n$ is mainly due to an application of an interpolation inequality in the proof of  \cite[Lemma 6.2]{Darwich2012Blowup},
also see Remarks 2.5--2.6 in \cite{Hu2024DampedNLS}. 
\end{remark}

\section{Generalized Avron-Herbst Transform}
\label{s:G-AH}

The original Avron-Herbst formula was introduced in \cite{AvronHerbst1977},
which was applied to solve NLS type equations in \cite{CarlesNakamura2004} in the non-damping case ($a=0$), and, \cite{Hu2024DampedNLS}  
in the damping case $(a>0)$
when (\ref{eq:dnls_V_A}) involves the Stark potential only. 
In the presence of $A=Mx$, 
we are able to construct a generalized Avron-Herbst transform, which is called the $\cG$-transform. 

\begin{proposition}\label{prop:gen_ah}
Let $\varphi$ be the solution to \eqref{eq:dnls} on $[0, T)$ with $0 < T \leq \infty$.
Define
	\begin{align}\label{eq:gen_ah}
	\mathcal{G}(\varphi)
	:= \varphi \left( t, e^{tM} x + 2 \int_0^t \int_0^r e^{sM} E ds dr \right)
	\exp \left\{ - i \left( x \cdot \int_0^t e^{- sM} E ds
	+ \int_0^t \left| \int_0^r e^{- sM} E ds  \right|^2 dr \right) \right\}.
	\end{align}
Then $u = \mathcal{G}(\varphi)$ is the solution to the Cauchy problem \eqref{eq:dnls_V_A} on $[0, T)$ and $u(0) = \varphi(0) = u_0(x)$.

This relation is invertible and its inverse is given by
	\begin{align}\label{eq:inv_gen_ah}
	\varphi(t, x)&=\cG\inv (u)(t,x)\notag\\
	&:= u \left( t, e^{- tM} x - 2 \int_0^t \int_{t - r}^t e^{- sM} E ds dr \right) \nonumber \\
	&\qquad \cdot \exp \left\{ i \left( x \cdot \int_0^t e^{sM} E ds 
	- 2 \int_0^t \int_0^r e^{sM} E ds dr \cdot \int_0^t e^{sM} E ds
	+ \int_0^t \left| \int_0^r e^{- sM} E ds  \right|^2 dr \right) \right\}.
	\end{align}
\end{proposition}

\begin{proof}
The proof is straightforward.
For clarity of the calculation,
we set
	\begin{align*}
	y := e^{tM} x + 2 \int_0^t \int_0^r e^{sM} E ds dr \qquad
	\text{ and } \qquad
	\phi := x \cdot \int_0^t e^{- sM} E ds
	+ \int_0^t \left| \int_0^r e^{- sM} E ds  \right|^2 dr,
	\end{align*}
so
	\begin{align*}
	u(t, x)
	= \varphi(t, y)
	e^{- i \phi}.
	\end{align*}
We will take derivatives of $u$ and bring them back into \eqref{eq:dnls_V_A}.
First we have
	\begin{align*}
	u_t
	&= \Big[ \varphi(t, y) \Big]_t
	e^{- i \phi}
	+ \varphi(t, y)
	\Big[ e^{- i \phi} \Big]_t \\
	&= \left[ \varphi_t(t, y)
	+ \left( M e^{tM} x + 2 \int_0^t e^{sM} E ds \right) \cdot \nabla\varphi(t, y) \right]
	e^{- i \phi} \\
	&\qquad + \varphi(t, y)
	\left[ - i \left( x \cdot (e^{- tM} E) + \left| \int_0^t e^{- sM} E ds  \right|^2 \right) e^{- i \phi} \right],
	\end{align*}
so
	\begin{align*}
	\textup{LHS of }\eqref{eq:dnls_V_A}
	&= iu_t \\
	&= \left[ i \varphi_t(t, y)
	+ i (M e^{tM} x) \cdot \nabla\varphi(t, y) + 2 i \int_0^t e^{sM} E ds \cdot \nabla\varphi(t, y) \right. \\
	&\qquad \left. + \varphi(t, y) x \cdot (e^{- tM} E)
	+ \varphi(t, y) \left| \int_0^t e^{- sM} E ds  \right|^2 \right] e^{- i \phi}.
	\end{align*}
Next,
we have
	\begin{align}\label{eq:nabla_u}
	\nabla u
	&= \nabla \Big[ \varphi(t, y) \Big]
	e^{- i \phi}
	+ \varphi(t, y)
	\nabla \Big[ e^{- i \phi} \Big] \nonumber \\
	&= \Big[ (e^{tM})^T \nabla \varphi(t, y) \Big]
	e^{- i \phi}
	+ \varphi(t, y)
	\left[ \left( - i \int_0^t e^{- sM} E ds \right) e^{- i \phi} \right],
	\end{align}
and
	\begin{align*}
	\Delta u
	&= \Delta \Big[ \varphi(t, y) \Big]
	e^{- i \phi}
	+ 2 \nabla \Big[ \varphi(t, y) \Big]
	\cdot \nabla \Big[ e^{- i \phi} \Big]
	+ \varphi(t, y)
	\Delta \Big[ e^{- i \phi} \Big] \\
	&= \Big[ \Delta \varphi(t, y) \Big]
	e^{- i \phi}
	+ 2 \Big[ (e^{tM})^T \nabla \varphi(t, y) \Big]
	\cdot \left[ \left( - i \int_0^t e^{- sM} E ds \right) e^{- i \phi} \right]
	+ \varphi(t, y)
	\left[ - \left| \int_0^t e^{- sM} E ds \right|^2 e^{- i \phi} \right],
	\end{align*}
so
	\begin{align*}
	\textup{RHS of }\eqref{eq:dnls_V_A}
	&= - \Delta u + (E \cdot x) u - |u|^{p - 1} u + i A \cdot \nabla u - i a u \\
	&= \Big[ - \Delta \varphi(t, y)
	+ 2 i \Big( (e^{tM})^T \nabla \varphi(t, y) \Big) \cdot \int_0^t e^{- sM} E ds
	+ \varphi(t, y) \left| \int_0^t e^{- sM} E ds \right|^2
	+ (E \cdot x) \varphi(t, y) \\
	&\qquad - |\varphi(t, y)|^{p - 1} \varphi(t, y)
	+ i (Mx) \cdot \Big( (e^{tM})^T \nabla \varphi(t, y) \Big)
	+ (Mx) \cdot \varphi(t, y) \int_0^t e^{-sM} E ds
	- i a \varphi(t, y) \Big] e^{- i \phi} \\
	&= \Big[ - \Delta \varphi(t, y)
	+ 2 i \nabla \varphi(t, y) \cdot \int_0^t e^{sM} E ds
	+ \varphi(t, y) \left| \int_0^t e^{- sM} E ds \right|^2
	+ (E \cdot x) \varphi(t, y) \\
	&\qquad - |\varphi(t, y)|^{p - 1} \varphi(t, y)
	+ i (e^{tM} Mx) \cdot \nabla \varphi(t, y)
	+ x \varphi(t, y) \cdot (e^{-tM} E - E)
	- i a \varphi(t, y) \Big] e^{- i \phi}.
	\end{align*}
Recalling equation \eqref{eq:dnls},
we see that the LHS and the RHS of \eqref{eq:dnls_V_A} are equal.
\end{proof}

\begin{remark}\label{rem:Galilean}
Here we explain how the formula is obtained.
The A-H transform is
	\begin{align*}
	{\cG_0}:
    \varphi\mapsto 
	 \varphi(t, x + t^2 E)
	e^{- i (tE \cdot x + |E|^2 t^3/3)}.
	\end{align*}
Since there is a rotation term,
we assume the generalized  transform takes the form
	\begin{align}
	u(t, x)
	= \varphi(t, e^{tM}x + R(t))
	e^{- i (D(t) \cdot x + F(t))},
\label{U:phi:AV}
    \end{align}
and we need to solve for the parameters $R$,
$D$,
and $F$.
{This amounts to finding a Galilean form of the solution of (\ref{eq:dnls_V_A})
from (\ref{eq:dnls})
with respect to the perturbation with $A$ and $V_E$.
}
For simplicity,
we let
	\begin{align*}
	y := e^{tM}x + R(t) \qquad
	\text{ and } \qquad
	\phi := D(t) \cdot x + F(t).
	\end{align*}
The ansatz $u(t, x)
	= \varphi(t, y)
	e^{- i \phi}$
leads to  
 the following ODEs
	\begin{align}
	R' = 2 e^{tM} D, \qquad
	D' = - M D + E, \qquad
	\text{ and } \qquad
	F' = |D|^2.
\label{ODE:AV}
    \end{align}
Meanwhile,
the initial condition $u(0, x) = \varphi(0, x)$
  requires 
	\begin{align*}
	R(0) = 0, \qquad
	D(0) = 0, \qquad
	\text{ and } \qquad
	F(0) = 0.
	\end{align*}
Now, we solve the system (\ref{ODE:AV}) to obtain
	\begin{align}
	D(t) = \int_0^t e^{- sM} E ds, \quad
	F(t) = \int_0^t \left| \int_0^r e^{- sM} E ds  \right|^2 dr, \quad
	\text{ and } \quad
	R(t) = 2 \int_0^t \int_0^r e^{sM} E\, ds dr.\label{e:BDF}
	\end{align}
This gives the generalized A-H formula (\ref{eq:gen_ah}).
\end{remark}

\begin{remark}
If the system is rotation free,
i.e.,
$M = 0$,
then we can see that the $\cG$-transform and its inverse just become the classic Avron-Herbst formula
and its inverse:
	\begin{align*}
	\cG_0(\vphi)(t,x)
	= \varphi(t, x + t^2 E)
	e^{- i (tE \cdot x + |E|^2 t^3/3)}, \qquad
	(\cG_0\inv u)(t, x)
	= u(t, x - t^2 E)
	e^{i (tE \cdot x - 2 |E|^2 t^3/3)}.
	\end{align*}
\end{remark}

\begin{remark}
Here we show a specific example in 3d.
We assume that $M$ is in the Jordan canonical form
	\begin{align*}
	M
	= \begin{pmatrix}
		0 & \omega & 0 \\
		-\omega & 0 & 0 \\
		0 & 0 & 0
		\end{pmatrix}
	\end{align*}
for some $\omega > 0$.
(All $3 \times 3$ skew-symmtric matrices are similar to this form.)
Then
	\begin{align*}
	e^{tM}
	= \begin{pmatrix}
		\cos(\omega t) & \sin(\omega t) & 0 \\
		- \sin(\omega t) & \cos(\omega t) & 0 \\
		0 & 0 & 1
		\end{pmatrix},
	\end{align*}
and the integrals in \eqref{eq:gen_ah} are
	\begin{align*}
	\int_0^t \int_0^r e^{sM} E ds dr
	= \begin{pmatrix}
		- \frac{E_1}{\omega^2} \cos(\omega t) - \frac{E_2}{\omega^2} \sin(\omega t)
		+ \frac{E_2}{\omega} t + \frac{E_1}{\omega^2} \\[7pt]
		- \frac{E_2}{\omega^2} \cos(\omega t) + \frac{E_1}{\omega^2} \sin(\omega t)
		- \frac{E_1}{\omega} t + \frac{E_2}{\omega^2} \\[7pt]
		\frac{E_3}{2} t^2
		\end{pmatrix},
	\end{align*}
	\begin{align*}
	\int_0^t e^{- sM} E ds
	= \begin{pmatrix}
		\frac{E_2}{\omega} \cos(\omega t) + \frac{E_1}{\omega} \sin(\omega t) - \frac{E_2}{\omega} \\[7pt]
		- \frac{E_1}{\omega} \cos(\omega t) + \frac{E_2}{\omega} \sin(\omega t) + \frac{E_1}{\omega} \\[7pt]
		E_3 t
		\end{pmatrix},
	\end{align*}
and
	\begin{align*}
	\int_0^t \left| \int_0^r e^{- sM} E ds  \right|^2 dr
	= \frac{2 (E_1^2 + E_2^2)}{\omega^2} t
	- \frac{2 (E_1^2 + E_2^2)}{\omega^3} \sin(\omega t)
	+ \frac{E_3^2}{3} t^3.
	\end{align*}
\end{remark}

\section{Proof of Theorem \ref{thm:dnls_V_A_threshhold}}
\label{s:proof-loglog}

Now we provide a proof of Theorem \ref{thm:dnls_V_A_threshhold}
using the generalized Avron-Herbst transform and Theorem \ref{thm:dnls_threshhold}.

\begin{proof}[Proof of Theorem \ref{thm:dnls_V_A_threshhold}]
If $\|u_0\|_{L^2} \leq \|Q\|_{L^2}$,
then according to Theorem \ref{thm:dnls_threshhold},
there exists a global solution $\varphi$ to the Cauchy problem \eqref{eq:dnls} with $\varphi(0) = u_0$.
Thus by  the $\mathcal{G}$-transform $u=\mathcal{G}(\varphi)$ in \eqref{eq:gen_ah},
we obtain the global solution $u$ to Equation \eqref{eq:dnls_V_A}.
This proves (a).

To show (b),
we set $\alpha_0 = \delta_0$ as in Theorem \ref{thm:dnls_threshhold}.
For each $\alpha \in (0, \alpha_0)$,
by Theorem \ref{thm:dnls_threshhold} there exists an initial value $u_0$
such that $\|u_0\|_{L^2} = \|Q\|_{L^2} + \alpha$
and the solution $\varphi$ to the Cauchy problem \eqref{eq:dnls} with this $u_0$ blows up at $T_{\max}$
with the log-log speed \eqref{eq:loglog_speed}.
By \eqref{eq:gen_ah},
we obtain the solution $u$ on $[0, T_{\max})$ to the Cauchy problem \eqref{eq:dnls_V_A} that also blows up at $T_{\max}$.
To evaluate the blowup speed of $u$,
recall \eqref{eq:nabla_u} as
	\begin{align*}
	\nabla u
	= \Big[ (e^{tM})^T \nabla \varphi(t, y) \Big]
	e^{- i \phi}
	+ \varphi(t, y)
	\left[ \left( - i \int_0^t e^{- sM} E ds \right) e^{- i \phi} \right]
	:= \textup{I}
	+ \textup{II}.
	\end{align*}
For term \textup{I},
we have
	\begin{align*}
	\| \textup{I} \|_{L^2}^2
	= \int_{\mathbb{R}^n} \left| \Big[ (e^{tM})^T \nabla \varphi(t, y) \Big]
	e^{- i \phi} \right|^2 dx
	= \int_{\mathbb{R}^n} |\nabla \varphi(t, y)|^2 dx
	= \int_{\mathbb{R}^n} |\nabla \varphi(t, y)|^2 dy
	\approx \frac{\log \left| \log \left( T_{\max} - t \right) \right|}{T_{\max} - t}
	\end{align*}
as $t \rightarrow T_{\max}$.
For term \textup{II},
we have
	\begin{align*}
	\| \textup{II} \|_{L^2}
	&= \left\| \varphi(t, y)
	\left[ \left( - i \int_0^t e^{- sM} E ds \right) e^{- i \phi} \right] \right\|_{L^2(dx)}
	= \left| \int_0^t e^{- sM} E ds \right|
	\| \varphi(t) \|_{L^2} \\
	&\stackrel{\eqref{eq:mass_decay}}{=\joinrel=\joinrel=} \left| \int_0^t e^{- sM} E ds \right|
	e^{- at} \| u_0 \|_{L^2}
	\leq \left( \int_0^t \left| e^{- sM} E \right| ds \right)
	e^{- at} \| u_0 \|_{L^2}
	= t e^{- at} |E| \| u_0 \|_{L^2},
	\end{align*}
and this is apparently a bounded function in $t$ on $[0, \infty)$.
Hence we obtain the log-log speed for $\|\nabla u\|_{L^2}$
by putting together the estimates for terms \textup{I} and \textup{II}.
\end{proof}

\begin{remark}
Here we wish to emphasize the role of the damping term $- iau$.
Throughout this remark we assume the system is damping-free,
i.e.,
$a = 0$.
Then the generalized Avron-Herbst transform in Proposition \ref{prop:gen_ah} still works.
That is to say,
if $v$ is the solution to the standard NLS \eqref{eq:nls},
then $u := \mathcal{G}(v)$ is the solution to the Cauchy problem \eqref{eq:dnls_V_A} with $a = 0$.

For the standard NLS \eqref{eq:nls},
it is well-known that if $\|u_0\|_{L^2} < \|Q\|_{L^2}$,
then the solution $v$ is global in time,
and for each $c \geq 0$,
we can find initial values $u_0$ such that $\|u_0\|_{L^2} = \|Q\|_{L^2} + c$
and $u_0$ emanates a finite time blowup solution $v$.
This means the standard NLS admits the minimal mass blowup solutions
(when $\|u_0\|_{L^2} = \|Q\|_{L^2}$),
and Merle \cite{Merle1993Duke} showed that all such solutions are of the form
	\begin{align*}
	v(t, x)
	= \frac{1}{(T_{\max} - t)^{n/2}}
	e^{- \frac{i |x|^2}{4 (T_{\max} - t)}}
	e^{\frac{i}{T_{\max} - t}}
	Q \left( \frac{x}{T_{\max} - t} - x_0 \right)
	\end{align*}
for some $x_0 \in \mathbb{R}^n$.
By the generalized Avron-Herbst formula,
we can obtain a minimal mass blowup solution $u$
to the Cauchy problem \eqref{eq:dnls_V_A} with $a = 0$.
Precisely,
the solution is
	\begin{align*}
	u(t, x)
	&= \frac{1}{(T_{\max} - t)^{n/2}}
	\exp \left( - \frac{i \left| e^{tM} x + 2 \int_0^t \int_0^r e^{sM} E ds dr \right|^2}{4 (T_{\max} - t)} \right)
	e^{\frac{i}{T_{\max} - t}}
	Q \left( \frac{e^{tM} x + 2 \int_0^t \int_0^r e^{sM} E ds dr}{T_{\max} - t} - x_0 \right) \\
	&\qquad \cdot \exp \left\{ - i \left( x \cdot \int_0^t e^{- sM} E ds
	+ \int_0^t \left| \int_0^r e^{- sM} E ds  \right|^2 dr \right) \right\}.
	\end{align*}
Also,
similar to the proof of Theorem \ref{thm:dnls_V_A_threshhold},
we can show that $u$ blows up at the speed of $1/(T_{\max} - t)$.
This is in sharp contrast to the case $a > 0$,
where we can see that $\|u_0\|_{L^2} = \|Q\|_{L^2}$ will give us a global in time solution.
So with the damping term $- iau$,
the system in \eqref{eq:dnls_V_A} no longer has a minimal mass blowup solution.
\end{remark}

\section{Mass concentration for blowup solutions of damped RNLS (\ref{eq:dnls_V_A})}
\label{s:L2concentration}

Here we will prove a limiting profile result and use it to show that the first part (i) of
Theorem \ref{thm:dnls_V_A_threshhold} holds for all dimensions.

We first show a time evolution result for the energy $\mathcal{E}_0$ defined in \eqref{eq:energy}.

\begin{proposition}
If $u$ is a solution to equation \eqref{eq:dnls_V_A} on $[0, T)$,
then
	\begin{align}
	\frac{d}{dt} \mathcal{E}_{0}(u)
	= - 2 \int_{\mathbb{R}^n} i E u \cdot \nabla \overline{u} dx
	- 2 \int_{\mathbb{R}^n} a |\nabla u|^2 dx
	+ 2 \int_{\mathbb{R}^n} a |u|^{p + 1} dx. \label{eq:energy_0_decay}
	\end{align}
\end{proposition}

\begin{proof}
We have
	\begin{align*}
	\frac{d}{dt} \mathcal{E}_{0}(u)
	&= \int_{\mathbb{R}^n} \Big( \nabla u_t \cdot \nabla \overline{u}
	+ \nabla u \cdot \nabla \overline{u}_t \Big) dx
	- \frac{2}{p + 1} \int_{\mathbb{R}^n}
	\left( \frac{p + 1}{2} u^{\frac{p - 1}{2}} u_t \overline{u}^{\frac{p + 1}{2}}
	+ u^{\frac{p + 1}{2}} \frac{p + 1}{2} \overline{u}^{\frac{p - 1}{2}} \overline{u}_t \right) dx \\
	&= 2 \re \int_{\mathbb{R}^n} \nabla u_t \cdot \nabla \overline{u} dx
	- 2 \re \int_{\mathbb{R}^n} u^{\frac{p - 1}{2}} u_t \overline{u}^{\frac{p + 1}{2}} dx \\
	&= - 2 \re \int_{\mathbb{R}^n} u_t \Delta \overline{u} dx
	- 2 \re \int_{\mathbb{R}^n} u_t |u|^{p - 1} \overline{u} dx \\
	&= - 2 \re \int_{\mathbb{R}^n} u_t \Big( \Delta \overline{u}
	+ |u|^{p - 1} \overline{u} \Big) dx.
	\end{align*}
Since $u$ in \eqref{eq:dnls_V_A} can be written as
	\begin{align*}
	u_t
	= i \Delta u
	- i (E \cdot x) u
	+ i |u|^{p - 1} u
	+ A \cdot \nabla u
	- a u,
	\end{align*}
we bring this into the derivative of $\mathcal{E}_0(u)$ and get
	\begin{align*}
	\frac{d}{dt} \mathcal{E}_{0}(u)
	&= - 2 \re \int_{\mathbb{R}^n} \Big( i \Delta u
	- i (E \cdot x) u
	+ i |u|^{p - 1} u
	+ A \cdot \nabla u
	- a u \Big)
	\Big( \Delta \overline{u}
	+ |u|^{p - 1} \overline{u} \Big) dx \\
	&= - 2 \re \int_{\mathbb{R}^n} \Big( i \Delta u
	+ i |u|^{p - 1} u \Big)
	\Big( \Delta \overline{u}
	+ |u|^{p - 1} \overline{u} \Big) dx \\
	&\qquad - 2 \re \int_{\mathbb{R}^n} \Big( - i (E \cdot x) u
	+ A \cdot \nabla u
	- a u \Big)
	\Big( \Delta \overline{u}
	+ |u|^{p - 1} \overline{u} \Big) dx.
	\end{align*}
Apparently the first integral in the last equation is pure-imaginary-valued,
so its real part is zero.
Hence,
we get
	\begin{align*}
	\frac{d}{dt} \mathcal{E}_{0}(u)
	&= - 2 \re \int_{\mathbb{R}^n} \Big( - i (E \cdot x) u
	+ A \cdot \nabla u
	- a u \Big)
	\Big( \Delta \overline{u}
	+ |u|^{p - 1} \overline{u} \Big) dx \\
	&= 2 \re \int_{\mathbb{R}^n} i (E \cdot x) u \Delta \overline{u} dx
	- 2 \re \int_{\mathbb{R}^n} A \cdot \nabla u \Delta \overline{u} dx
	+ 2 \re \int_{\mathbb{R}^n} a u \Delta \overline{u} dx \\
	&\qquad + 2 \re \int_{\mathbb{R}^n} i (E \cdot x) u |u|^{p - 1} \overline{u} dx
	- 2 \re \int_{\mathbb{R}^n} A \cdot \nabla u |u|^{p - 1} \overline{u} dx
	+ 2 \re \int_{\mathbb{R}^n} a u |u|^{p - 1} \overline{u} dx \\
	&:= \textup{I}
	+ \textup{II}
	+ \textup{III}
	+ \textup{IV}
	+ \textup{V}
	+ \textup{VI}.
	\end{align*}
For term \textup{I},
we have
	\begin{align*}
	\textup{I}
	&= 2 \re \int_{\mathbb{R}^n} i (E \cdot x) u \Delta \overline{u} dx
	= - 2 \re \int_{\mathbb{R}^n} i \nabla \Big( (E \cdot x) u \Big) \cdot \nabla \overline{u} dx
	= - 2 \re \int_{\mathbb{R}^n} i \Big( E u + (E \cdot x) \nabla u \Big) \cdot \nabla \overline{u} dx \\
	&= - 2 \re \int_{\mathbb{R}^n} i E u \cdot \nabla \overline{u} dx
	- 2 \re \int_{\mathbb{R}^n} i (E \cdot x) |\nabla u|^2 dx
	= - 2 \re \int_{\mathbb{R}^n} i E u \cdot \nabla \overline{u} dx.
	\end{align*}
Since
	\begin{align*}
	\int_{\mathbb{R}^n} i E u \cdot \nabla \overline{u} dx
	= - \int_{\mathbb{R}^n} i \nabla \cdot (E u) \overline{u} dx
	= - \int_{\mathbb{R}^n} i E \cdot \nabla u \overline{u} dx
	= \overline{\int_{\mathbb{R}^n} i E u \cdot \nabla \overline{u} dx},
	\end{align*}
we know the integral is real-valued,
and hence
	\begin{align*}
	\textup{I}
	= - 2 \re \int_{\mathbb{R}^n} i E u \cdot \nabla \overline{u} dx
	= - 2 \int_{\mathbb{R}^n} i E u \cdot \nabla \overline{u} dx.
	\end{align*}
For term \textup{II},
by letting $M = (m_{k \ell})_{n \times n}$ we have
	\begin{align*}
	\textup{II}
	&= - 2 \re \int_{\mathbb{R}^n} A \cdot \nabla u \Delta \overline{u} dx
	= - 2 \re \int_{\mathbb{R}^n} \left( \sum_k \left( \sum_{\ell} m_{k \ell} x_\ell \right) u_{x_k} \right)
	\sum_{j} \overline{u}_{x_j x_j} dx \\
	&= 2 \re \int_{\mathbb{R}^n} \left( \sum_k \sum_{\ell} m_{k \ell} x_\ell u_{x_k} \right)_{x_j}
	\sum_{j} \overline{u}_{x_j} dx
	= 2 \re \int_{\mathbb{R}^n} \sum_{k, \ell, j} \Big( m_{k \ell} x_\ell u_{x_k} \Big)_{x_j}
	\overline{u}_{x_j} dx \\
	&= 2 \re \int_{\mathbb{R}^n} \sum_{k, \ell, j} \Big( m_{k \ell} \delta_{\ell, j} u_{x_k}
	+ m_{k \ell} x_\ell u_{x_k x_j} \Big)
	\overline{u}_{x_j} dx \\
	&= 2 \re \int_{\mathbb{R}^n} \sum_{k, j} m_{k j} u_{x_k} \overline{u}_{x_j} dx
	+ 2 \re \int_{\mathbb{R}^n} \sum_{k, \ell, j} m_{k \ell} x_\ell u_{x_k x_j} \overline{u}_{x_j} dx \\
	&:= \textup{II}_1 + \textup{II}_2.
	\end{align*}
For term $\textup{II}_1$,
we have
	\begin{align*}
	\textup{II}_1
	&= 2 \re \int_{\mathbb{R}^n} \sum_{k, j} m_{k j} u_{x_k} \overline{u}_{x_j} dx
	= 2 \re \int_{\mathbb{R}^n} \nabla u^T M \nabla \overline{u} dx
	= 2 \re \int_{\mathbb{R}^n} \Big( \nabla u^T M \nabla \overline{u} \Big)^T dx \\
	&= 2 \re \int_{\mathbb{R}^n} \nabla \overline{u}^T M^T \nabla u dx
	= - 2 \re \int_{\mathbb{R}^n} \nabla \overline{u}^T M \nabla u dx
	= - 2 \re \int_{\mathbb{R}^n} \nabla u^T M \nabla \overline{u} dx
	= - \textup{II}_1,
	\end{align*}
hence
	\begin{align*}
	\textup{II}_1 = 0.
	\end{align*}
For term $\textup{II}_2$,
we have
	\begin{align*}
	\textup{II}_2
	&= 2 \re \int_{\mathbb{R}^n} \sum_{k, \ell, j} m_{k \ell} x_\ell u_{x_k x_j} \overline{u}_{x_j} dx
	= - 2 \re \int_{\mathbb{R}^n} \sum_{k, \ell, j} \Big( m_{k \ell} x_\ell \overline{u}_{x_j} \Big)_{x_k}
	u_{x_j} dx \\
	&= - 2 \re \int_{\mathbb{R}^n} \sum_{k, \ell, j} \Big( m_{k \ell} \delta_{\ell, k} \overline{u}_{x_j}
	+ m_{k \ell} x_\ell \overline{u}_{x_j x_k} \Big)
	u_{x_j} dx.
	\end{align*}
Since the diagonal entries of $M$ are all zeros,
we have
	\begin{align*}
	\textup{II}_2
	= - 2 \re \int_{\mathbb{R}^n} \sum_{k, \ell, j} m_{k \ell} x_\ell \overline{u}_{x_j x_k} u_{x_j} dx
	= - 2 \re \int_{\mathbb{R}^n} \sum_{k, \ell, j} m_{k \ell} x_\ell u_{x_j x_k} \overline{u}_{x_j} dx
	= - \textup{II}_2,
	\end{align*}
so
	\begin{align*}
	\textup{II}_2 = 0.
	\end{align*}
Therefore
	\begin{align*}
	\textup{II}
	= \textup{II}_1
	+ \textup{II}_2
	= 0.
	\end{align*}
For term \textup{III},
we have
	\begin{align*}
	\textup{III}
	= 2 \re \int_{\mathbb{R}^n} a u \Delta \overline{u} dx
	= - 2 \re \int_{\mathbb{R}^n} a \nabla u \cdot \nabla \overline{u} dx
	= - 2 \re \int_{\mathbb{R}^n} a |\nabla u|^2 dx
	= - 2 \int_{\mathbb{R}^n} a |\nabla u|^2 dx.
	\end{align*}
For term \textup{IV},
we have
	\begin{align*}
	\textup{IV}
	= 2 \re \int_{\mathbb{R}^n} i (E \cdot x) u |u|^{p - 1} \overline{u} dx
	= 2 \re \int_{\mathbb{R}^n} i (E \cdot x) |u|^{p + 1} dx
	= 0.
	\end{align*}
For term \textup{V},
we have
	\begin{align*}
	\textup{V}
	&= - 2 \re \int_{\mathbb{R}^n} A \cdot \nabla u |u|^{p - 1} \overline{u} dx
	= - 2 \re \int_{\mathbb{R}^n} A \cdot \nabla u u^{\frac{p - 1}{2}} \overline{u}^{\frac{p + 1}{2}} dx
	= 2 \re \int_{\mathbb{R}^n} \nabla \cdot \left( A u^{\frac{p - 1}{2}} \overline{u}^{\frac{p + 1}{2}} \right) u dx \\
	&= 2 \re \int_{\mathbb{R}^n} \left( \nabla \cdot A u^{\frac{p - 1}{2}} \overline{u}^{\frac{p + 1}{2}}
	+ A \cdot \frac{p - 1}{2} u^{\frac{p - 3}{2}} \nabla u \overline{u}^{\frac{p + 1}{2}}
	+ A u^{\frac{p - 1}{2}} \cdot \frac{p + 1}{2} \overline{u}^{\frac{p - 1}{2}} \nabla \overline{u} \right) u dx.
	\end{align*}
Since $A = Mx$,
we have $\nabla \cdot A = \textup{tr}(M) = 0$,
so
	\begin{align*}
	\textup{V}
	= 2 \re \int_{\mathbb{R}^n} \frac{p - 1}{2} A \cdot \nabla u |u|^{p - 1} \overline{u} dx
	+ 2 \re \int_{\mathbb{R}^n} \frac{p + 1}{2} A \cdot \nabla \overline{u} |u|^{p - 1} u dx
	= - \frac{p - 1}{2} \textup{V}
	- \frac{p + 1}{2} \textup{V}
	= - p \textup{V}.
	\end{align*}
Since $p \neq -1$,
we have
	\begin{align*}
	\textup{V}
	= 0.
	\end{align*}
For term \textup{VI},
we have
	\begin{align*}
	\textup{VI}
	= 2 \re \int_{\mathbb{R}^n} a u |u|^{p - 1} \overline{u} dx
	= 2 \re \int_{\mathbb{R}^n} a |u|^{p + 1} dx
	= 2 \int_{\mathbb{R}^n} a |u|^{p + 1} dx.
	\end{align*}
Collecting all estimates on \textup{I}--\textup{VI},
we get the desired result.
\end{proof}

\begin{remark}
 \label{re:Energy0-decay}   
Since $a$ is positive, it is easy to observe that nearing blowup time, 
the free energy $\mathcal{E}_0$ is essentially decreasing in time. 
\end{remark}

In addition,
we will use the following two results.
Lemma \ref{lem:f_limit} is a simple analysis statement.
 Proposition \ref{thm:compactness_lemma} is a refined compactness result that
characterizes the blow up solution to the mass-critical NLS \eqref{eq:nls}, due to 
 Hmidit and Keraani 
on the concentration compactness of blowup profile near maximal time \cite{HmidiKeraani2005}.

\begin{lemma}[\cite{ohta2009remarks}]\label{lem:f_limit}
Let $T \in (0, \infty)$,
and assume that $f: [0, T) \rightarrow \mathbb{R}^+$ is a continuous function.
If $\displaystyle \lim_{t \rightarrow T} f(t) = \infty$,
then there exists a sequence $\{ t_k \}$ in $\subseteq [0, T)$ such that
	\begin{align*}
	t_k \rightarrow T \qquad
	\textup{and} \qquad
	\frac{\displaystyle \int_0^{t_k} f(\tau) \ d\tau}{f(t_k)} \rightarrow 0 \qquad
	\textup{as} \qquad
	k \rightarrow \infty.
	\end{align*}
\end{lemma}

\begin{proposition}
[\cite{HmidiKeraani2005}]\label{thm:compactness_lemma}
Let $\{ v_k \}$ be a bounded sequence in $H^1(\mathbb{R}^n)$ such that
	\begin{align}\label{eq:upper_bound}
	\limsup_{k \rightarrow \infty} \| \nabla v_k \|_{L^2} \leq M
	\end{align}
and
	\begin{align}\label{eq:lower_bound}
	\limsup_{k \rightarrow \infty} \| v_k \|_{L^{2 + \frac{4}{n}}} \geq m.
	\end{align}
Then there exists $V$ in $H^1$ and a sequence $\{ x_k \} \subseteq \mathbb{R}^n$ such that
(up to a subsequence)
	\begin{align*}
	v_k (\cdot + x_k) \rightharpoonup V \quad weakly,\quad
	\textup{and} \quad
	\| V \|_{L^2} \geq \left( \frac{n}{n + 2} \right)^\frac{n}{4} \frac{m^{\frac{n}{2} + 1} + 1}{M^{\frac{n}{2}}} \| Q \|_{L^2}.
	\end{align*}
\end{proposition}

Now we are in a position to prove  the second main result, Theorem \ref{thm:limiting_profile}.

\begin{proof}[Proof of Theorem \ref{thm:limiting_profile}]
Let $G(u)$ be the right-hand side of the equation \eqref{eq:energy_0_decay}:
	\begin{align*}
	G(u)
	:= - 2 \int_{\mathbb{R}^n} i E u \cdot \nabla \overline{u} dx
	- 2 \int_{\mathbb{R}^n} a |\nabla u|^2 dx
	+ 2 \int_{\mathbb{R}^n} a |u|^{2 + 4/n} dx.
	\end{align*}
Integrating \eqref{eq:energy_0_decay} on $[0, t)$,
we have
	\begin{align}\label{eq:E_G}
	\mathcal{E}_0(u(t))
	= \mathcal{E}_0(u_0)
	+ \int_0^t  G(u(\tau)) d\tau.
	\end{align}
Now we give an estimate of $G(u)$.
By H\"older's inequality and the mass decay \eqref{eq:mass_decay},
we have
	\begin{align*}
	\left| \int_{\mathbb{R}^n} E \cdot u \nabla \overline{u} dx \right|
	&\leq \| E \cdot u(t) \|_{L^2} \| \nabla u(t) \|_{L^2} \\
	&= |E| \, \| u(t) \|_{L^2} \| \nabla u(t) \|_{L^2}
	\leq |E| \, \| u_0 \|_{L^2} \| \nabla u(t) \|_{L^2},
	\end{align*}
and by Gagliardo-Nirenberg inequality and \eqref{eq:mass_decay},
we have
	\begin{align*}
	\left\| u(t) \right\|_{L^{2 + \frac{4}{n}}}^{2 + \frac{4}{n}}
	\leq C \left\| u(t) \right\|_{L^{2}}^{\frac{4}{n}} \left\| \nabla u(t) \right\|_{L^{2}}^{2}
	\leq C \left\| u_0 \right\|_{L^{2}}^{\frac{4}{n}} \left\| \nabla u(t) \right\|_{L^{2}}^{2},
	\end{align*}
so
	\begin{align}
	\left| G( u(t) ) \right|
	&\leq 2 |E| \, \| u_0 \|_{L^2} \| \nabla u(t) \|_{L^2}
	+ 2a \left\| \nabla u(t) \right\|_{L^2}^2
	+ 2a C \left\| u_0 \right\|_{L^{2}}^{\frac{4}{n}} \left\| \nabla u(t) \right\|_{L^2}^2 \notag \\
	&\lesssim \| \nabla u(t) \|_{L^2} + \| \nabla u(t) \|_{L^2}^2. \label{eq:G_estimate}
	\end{align}
Since $\left\| \nabla u(t) \right\|_{L^2} \rightarrow \infty$ as $t \rightarrow T_{\max}$,
by Lemma \ref{lem:f_limit},
there exists a sequence $t_k \rightarrow T_{\max}$ such that
	\begin{align*}
	\frac{\displaystyle \int_0^{t_k} \left( \| \nabla u(\tau) \|_{L^2} + \| \nabla u(\tau) \|_{L^2}^2 \right) d\tau}
	{\| \nabla u(t_k) \|_{L^2} + \| \nabla u(t_k) \|_{L^2}^2} \rightarrow 0\,,
	\end{align*}
so by \eqref{eq:G_estimate} we have
	\begin{align}\label{eq:integral_control}
	\frac{\displaystyle \int_0^{t_k} G( u(\tau) ) \ d\tau}{\left\| \nabla u(t_k) \right\|_{L^2}^2}
	\rightarrow 0.
	\end{align}
Let
	\begin{align*}
	\rho(t) := \frac{\| \nabla Q \|_{L^2}}{\| \nabla u(t) \|_{L^2}}\,, \qquad
	v(t, x) := \rho^{\frac{n}{2}} u(t, \rho x), \qquad
	\rho_k := \rho(t_k), \qquad
	v_k(x) := v(t_k, x).
	\end{align*}
Now we check that $\{ v_k \}$ defined above satisfies the assumptions in Proposition \ref{thm:compactness_lemma}.
Firstly,
by the mass decay \eqref{eq:mass_decay},
we have
	\begin{align*}
	\| v_k \|_{L^2}
	= \| u(t_k) \|_{L^2}
	\leq \| u_0 \|_{L^2},
	\end{align*}
showing the boundedness of $\{ v_k \}$.
Secondly,
since
	\begin{align*}
	\| \nabla v_k \|_{L^2}
	= \rho_k \| \nabla u(t_k) \|_{L^2}
	= \| \nabla Q \|_{L^2},
	\end{align*}
we know that inequality \eqref{eq:upper_bound} is satisfied with $M = \| \nabla Q \|_{L^2}$.
Finally,
by \eqref{eq:energy},
\eqref{eq:E_G},
and \eqref{eq:integral_control},
we have
	\begin{align*}
	\mathcal{E}_0(v_k)
	&= \| \nabla v_k \|_{L^2}^2
	- \frac{n}{n + 2} \| v_k \|_{L^{2 + \frac{4}{n}}}^{2 + \frac{4}{n}} \\
	&= \rho_k^2 \| \nabla u(t_k) \|_{L^2}^2
	- \frac{n}{n + 2} \left( \rho_k^2 \| u(t_k) \|_{L^{2 + \frac{4}{n}}}^{2 + \frac{4}{n}} \right) \\
	&= \rho_k^2 \, \mathcal{E}_0( u(t_k) ) \\
	&= \rho_k^2 \, \mathcal{E}_0(u_0)
	+ \rho_k^2 \, \int_0^{t_k}  G(u(\tau)) d\tau \\
	&= \frac{\| \nabla Q \|_{L^2}^2 \mathcal{E}_0(u_0)}{\| \nabla u(t_k) \|_{L^2}^2}
	+ \| \nabla Q \|_{L^2}^2  \frac{\displaystyle \int_0^{t_k}  G(u(\tau)) d\tau}{\| \nabla u(t_k) \|_{L^2}^2}
	\rightarrow 0 \qquad
	\textup{as } k \rightarrow \infty,
	\end{align*}
or equivalently,
	\begin{align*}
	\| v_k \|_{L^{2 + \frac{4}{n}}}^{2 + \frac{4}{n}}
	\rightarrow \frac{n + 2}{n} \| \nabla v_k \|_{L^2}^2
	= \frac{n + 2}{n} \| \nabla Q \|_{L^2}^2\,,
	\end{align*}
so inequality \eqref{eq:lower_bound} is also satisfied
with $m = \left( \frac{n + 2}{n} \| \nabla Q \|_{L^2}^2 \right)^\frac{n}{2n + 4}$.
Hence by Proposition \ref{thm:compactness_lemma},
there exists $V\in H^1$ and a sequence $\{ x_k \} \subseteq \mathbb{R}^n$ such that
	\begin{align}\label{eq:weak_convergence}
	\rho_k^\frac{n}{2} u(t_k, \rho_k \cdot + x_k) \rightharpoonup V
	\end{align}
weakly in $H^1$,
and
	\begin{align*}
	\| V \|_{L^2}
	&\geq \left( \frac{n}{n + 2} \right)^\frac{n}{4} \frac{m^{\frac{n}{2} + 1} + 1}{M^{\frac{n}{2}}} \| Q \|_{L^2} \\
	&= \left( \frac{n}{n + 2} \right)^\frac{n}{4}
	\frac{\left( \frac{n + 2}{n} \| \nabla Q \|_{L^2}^2 \right)^{\frac{n}{4}} + 1}{\| \nabla Q \|_{L^2}^{\frac{n}{2}}} \| Q \|_{L^2}
	\geq \| Q \|_{L^2}.
	\end{align*}
By \eqref{eq:weak_convergence},
for every $R > 0$,
there is
	\begin{align*}
	\liminf_{k \rightarrow \infty} \int_{|x| \leq R} \rho_k^n \left| u(t_k, \rho_k x + x_k) \right|^2 dx
	\geq \int_{|x| \leq R} \left| V \right|^2 dx,
	\end{align*}
or equivalently,
	\begin{align*}
	\liminf_{k \rightarrow \infty} \int_{|x - x_k| \leq \rho_k R} \left| u(t_k, x) \right|^2 dx
	\geq \int_{|x| \leq R} \left| V \right|^2 dx.
	\end{align*}

Now let $w(t)$ be a function satisfying $w(t) \| \nabla u(t) \|_{L^2} \rightarrow \infty$ as $t \rightarrow T_{\max}$.
Then $\frac{w(t_k)}{\rho_k} \rightarrow \infty$ as $k \rightarrow \infty$,
so $\frac{w(t_k)}{\rho_k} \geq R$ for $k$ large enough.
Hence,
	\begin{align*}
	\liminf_{k \rightarrow \infty} \sup_{y \in \mathbb{R}^n} \int_{|x - y| \leq w(t_k)} \left| u(t_k, x) \right|^2 dx
	&\geq \liminf_{k \rightarrow \infty} \sup_{y \in \mathbb{R}^n} \int_{|x - y| \leq \rho_k R} \left| u(t_k, x) \right|^2 dx \\
	&\geq \liminf_{k \rightarrow \infty} \int_{|x - x_k| \leq \rho_k R} \left| u(t_k, x) \right|^2 dx \\
	&\geq \int_{|x| \leq R} \left| V \right|^2 dx,
	\end{align*}
and letting $R \rightarrow \infty$,
we have
	\begin{align*}
	\liminf_{k \rightarrow \infty} \sup_{y \in \mathbb{R}^n} \int_{|x - y| \leq w(t_k)} \left| u(t_k, x) \right|^2 dx
	\geq \int_{\mathbb{R}^n} \left| V \right|^2 dx
	\geq \| Q \|_{L^2}^2.
	\end{align*}
For every $t \in [0, T_{\max})$,
the function
	\begin{align*}
	y \mapsto \int_{|x - y| \leq w(t)} \left| u(t, x) \right|^2 dx
	\end{align*}
is continuous and vanishes as $|y| \rightarrow \infty$,
so the supremum is attained at some point $x(t) \in \mathbb{R}^n$.
Therefore,
	\begin{align*}
	\liminf_{k \rightarrow \infty} \int_{|x - x(t_k)| \leq w(t_k)} \left| u(t_k, x) \right|^2 dx
	= \liminf_{k \rightarrow \infty} \sup_{y \in \mathbb{R}^n} \int_{|x - y| \leq w(t_k)} \left| u(t_k, x) \right|^2 dx
	\geq \| Q \|_{L^2}^2\,,
	\end{align*}
and the proof of Theorem \ref{thm:limiting_profile} is complete.
\end{proof}

As a corollary of Theorem \ref{thm:limiting_profile} we have

\begin{corollary}\label{cor:proof_a}
\begin{enumerate}[label=\textup{(\roman*)}]
    \item 
Theorem \ref{thm:dnls_V_A_threshhold} (i) holds for all dimensions $n\ge 1$.
\item Suppose $u(t)$ is a blowup solution in the sense of Theorem \ref{eq:dnls_V_A} (ii).
If taking\newline \mbox{$w(t)=o((T-t)^{1/2}(\log|\log (T-t)|))^{-1/2}$,} then (\ref{e:mass-concentration})  holds in  
\mbox{
 $\{ |x-x(t)|\le w(t) \}$.}   
In particular, the $L^2$ concentration
(\ref{e:mass-concentration}) takes place in the region
\begin{equation}
 \{ |x-x(t)|\le O((T-t)^{1/2}(\log|\log (T-t)|))^{-1/2+\veps}  \}.   
\end{equation}
\end{enumerate}
\end{corollary}

\begin{proof}
Assume  $\| u_0 \|_{L^2} \leq \| Q \|_{L^2}$ and $u$ blows up at $T_{\max} < \infty$.  
Then by  (\ref{e:mass-concentration})
(taking $w(t) \equiv 1$),
we have
(up to a subsequence)
	\begin{align*}
	\liminf_{t \rightarrow T_{\max}} \| u(t) \|_{L^2 \left( |x - x(t)| < 1 \right)}
	\geq \| Q \|_{L^2}
	\end{align*}
for some function $x(t) \in \mathbb{R}^n$.
However by \eqref{eq:mass_decay},
$\| u(t) \|_{L^2}$ decays in $t$,
so its limit inferior will be strictly less than $\| Q \|_{L^2}$,
contradictory to the prior inequality.
\end{proof}

\begin{remark} \label{re:blup-time}
By Theorem \ref{thm:limiting_profile},
if $\| u_0 \|_{L^2} > \| Q \|_{L^2}$ and $u$ blows up at finite time $T_{\max}$,
then $T_{\max} \leq a^{-1}\log(\| u_0 \|_{L^2} / \| Q \|_{L^2})$.
\end{remark}

\section{Blowup rates in $L^r$ norms with $r\in (2,\infty]$}
\label{s:Lebesgue}

In Section \ref{s:proof-loglog}, when $p=1+4/n$ we show the existence of blowup solutions of (\ref{eq:dnls_V_A}) that admit $\log$-$\log$ blowup speed for $u_0$ in $\mathcal{B}_\al$
slightly above the ground state $Q$.  
In this section, we further derive the blowup rate in the $L^r$ scale where $r\in (2, \infty]$ and 
 the profile of blowup solution of (\ref{eq:dnls_V_A})
admits the asymptotics 
\begin{align*}
 u(t,x)= \frac{e^{i\theta(t)}}{\lam(t)^{n/2}}   
Q_b(\frac{x-x(t)}{\lambda(t)}) +o(1) 
\qquad \text{as $t\to T_*=T_{max}$}, 
\end{align*}
where $\lam=\lambda(t)=\norm{\nabla u(t)}_2^{-1} $
and $Q_b$ is a regularization of the degenerate profile variant of $Q$, cf. 
\cite{MerleRaphael2005, Darwich2012Blowup, Hu2024DampedNLS}. 

Part (ii) of  Theorem \ref{thm:dnls_V_A_threshhold} concerns the gradient of \(u\). We shall derive
from it the blow-up rates for the norms \(\norm{u(t)}_{L^r}\), including
\(r=\infty\), under the same hypotheses. Let \(u\) be a solution as in
part (ii), with blow-up time \(T_*<\infty\), and define
\begin{equation}
\Lambda(t):=\frac{\log|\log(T_*-t)|}{T_*-t},
\qquad
\ell(t):=|\log(T_*-t)|\,\log|\log(T_*-t)|,
\qquad t<T_*,\ T_*-t<e^{-1}.
\label{eq:ch4-Lambda}
\end{equation}
Then  both functions \(\Lambda,\ell\)  become positive, increase to \(+\infty\) 
 and
\begin{equation}
\frac{\ell(t)}{\Lambda(t)}=(T_*-t)\,|\log(T_*-t)|\longrightarrow0
\qquad\text{as $t\to T_*$}.
\label{eq:ch4-ell-over-Lambda}
\end{equation}
Part (ii) asserts the log-log law
\(\norm{\nabla u(t)}_{L^2}\sim\Lambda(t)^{1/2}\) for (\ref{eq:dnls_V_A}). 
 Specifically, there are a time
\(t_0\in[0,T_*)\) with \(T_*-t_0<1/e\) and constants \(0<c_1\le c_2\) such
that, for \(t_0\le t<T_*\),
\begin{equation}
\norm{\nabla u(t)}_{L^2}\le c_2\,\Lambda(t)^{1/2},
\tag{H\(^+\)}
\label{eq:grad-upper}
\end{equation}
\begin{equation}
\norm{\nabla u(t)}_{L^2}\ge c_1\,\Lambda(t)^{1/2}.
\tag{H\(^-\)}
\label{eq:grad-lower}
\end{equation}
\noindent
In this section, the letters \(C\)'s and \(c\)'s denote positive constants that depend on
\(n\), \(a\), \(E\), \(M\), and \(u_0\) only; their values may
change from one occurrence to the next.

\subsection{Reduction to damped NLS (\ref{eq:dnls})}
\label{ss:reduction}
Let  \(\varphi\) solve the damped equation
\eqref{eq:dnls} with \(\varphi(0)=u_0\). By uniqueness of
\(H^1\) solutions, \(\varphi\) is the solution of that equation with data
\(u_0\), defined on the same interval \([0,T_*)\) as \(u\). Since
\(u=e^{-i\phi}\vphi(t,y)\) with \(\phi=D(t)\cdot x+F(t)\) and
\(y=e^{tM}x+R(t)\),
\begin{equation}
u(t,x)=e^{-i(D(t)\cdot x+F(t))}\,\varphi\big(t,\,e^{tM}x+R(t)\big)
\label{eq:ch4-u-phi}
\end{equation}
in view of (\ref{U:phi:AV}) or, equivalently (\ref{eq:gen_ah}).
The matrix \(e^{tM}\) is orthogonal, so \(x\mapsto e^{tM}x+R(t)\) is a
measure-preserving bijection of \(\R^n\), and the phase factor has modulus
one. Consequently, for every \(r\in[1,\infty]\), the norms
\(\norm{u(t)}_{L^r}\) and \(\norm{\varphi(t)}_{L^r}\) are finite or infinite
together and
\begin{equation}
\norm{u(t)}_{L^r}=\norm{\varphi(t)}_{L^r},
\qquad
\norm{\varphi(t)}_{L^2}=e^{-at}\norm{u_0}_{L^2}\le\norm{u_0}_{L^2}.
\label{eq:ch4-Lr-equal}
\end{equation}
The gradients of \(u\) and \(\varphi\) differ by a bounded quantity. In virtue of \eqref{e:BDF}, we have 
\begin{equation}
\Big|\norm{\nabla u(t)}_{L^2}-\norm{\nabla\varphi(t)}_{L^2}\Big|
\le |D(t)|\,\norm{\vphi(t)}_{L^2}\le C_0,
\qquad 0\le t<T_*,
\label{eq:ch4-grad-u-phi}
\end{equation}
because \(D\) is bounded on \([0,T_*]\).

Put \(g(t):=\norm{\nabla\varphi(t)}_{L^2}^2\). Since \(\Lambda(t)\to\infty\),
enlarging \(t_0\) so that \(\Lambda(t)^{1/2}\ge2C_0/c_1\) and
\(\Lambda(t)^{1/2}\ge C_0\) on \([t_0,T_*)\), the bound
\eqref{eq:ch4-grad-u-phi} turns each half of the log-log law for \(u\) into the
same half for \(\varphi\):
\begin{align}
\text{\eqref{eq:grad-upper}} \ &\Longrightarrow\ g(t)\le(c_2+1)^2\,\Lambda(t),
\label{eq:g-upper}\\
\text{\eqref{eq:grad-lower}} \ &\Longrightarrow\ g(t)\ge\tfrac14c_1^2\,\Lambda(t),
\label{eq:g-lower}
\end{align}
for \(t_0\le t<T_*\). Indeed,
\(\norm{\nabla\varphi}_{L^2}\le\norm{\nabla u}_{L^2}+C_0\le(c_2+1)\Lambda^{1/2}\)
and
\(\norm{\nabla\varphi}_{L^2}\ge\norm{\nabla u}_{L^2}-C_0\ge \tfrac12 c_1\Lambda^{1/2}\).

\subsection{The damped energy}

Let \(E_0(\varphi):=\norm{\nabla\varphi}_{L^2}^2-\frac{2}{p+1}\norm{\varphi}_{L^{p+1}}^{p+1}\)
denote the energy. Along the solution \(\varphi\) of
\eqref{eq:dnls}, we have
\begin{equation}
\frac{d}{dt}E_0(\varphi(t))
=-2a\norm{\nabla\varphi}_{L^2}^2+2a\norm{\varphi}_{L^{p+1}}^{p+1}
=-a(p+1)\,E_0(\varphi(t))+a(p-1)\,g(t),
\label{eq:ch4-damped-energy}
\end{equation}
which is a special case of (\ref{eq:energy_decay}), or (\ref{eq:energy_0_decay}) 
where $A=V_E=0$.

The following lemma converts an equation of the form
\eqref{eq:ch4-damped-energy} into two-sided bounds. It is stated with a
bounded forcing term \(f\) for the sake of generality. 

\begin{lemma}\label{Lem:4.2}
Let \(y\in C^1([0,T_*))\), let \(g:[0,T_*)\to[0,\infty)\) be continuous,
and let \(f\) be a bounded continuous function on \([0,T_*)\), with
\(C_f:=\sup|f|\). Suppose
\begin{equation}
y'(t)+a(p+1)\,y(t)=a(p-1)\,g(t)+f(t),\qquad 0\le t<T_*.
\label{eq:ch4-ode-lemma}
\end{equation}
Then we have
\begin{itemize}
\item[(i)] \(y(t)\ge-|y(0)|-C_fT_*\) for all \(t\in[0,T_*)\). 
\item[(ii)] 
If \(g(t)\le C\,\Lambda(t)\) on \([t_0,T_*)\), then
there are \(c_4>0\) and \(t_2\in[t_0,T_*)\) with
\(y(t)\le c_4\,\ell(t)\) for \(t_2\le t<T_*\).
\item[(iii)] 
If in addition \(g(t)\ge c\,\Lambda(t)\) on
\([t_0,T_*)\), then there is \(c_3>0\) with \(y(t)\ge c_3\,\ell(t)\) for
\(t_2\le t<T_*\). %
In particular, \(y(t)\to+\infty\)
and \(y(t)/\Lambda(t)\to0\) as \(t\to T_*\,\).
\end{itemize}
\end{lemma}

\begin{proof}
Multiplying \eqref{eq:ch4-ode-lemma} by \(e^{a(p+1)t}\) and integrating,
\[
y(t)=e^{-a(p+1)t}y(0)+\int_0^te^{-a(p+1)(t-s)}\big[a(p-1)g(s)+f(s)\big]\,ds.
\]
For \(0\le s\le t<T_*\) we have
\(e^{-a(p+1)T_*}\le e^{-a(p+1)(t-s)}\le1\), and \(g\ge0\). Hence
\begin{align}
y(t)&\le|y(0)|+C_fT_*+a(p-1)\int_0^tg(s)\,ds,
\label{eq:ch4-ode-upper}
\\
y(t)&\ge-|y(0)|-C_fT_*+a(p-1)e^{-a(p+1)T_*}\int_{t_0}^tg(s)\,ds
\ge-|y(0)|-C_fT_*.
\label{eq:ch4-ode-lower}
\end{align}
The last inequality in \eqref{eq:ch4-ode-lower} is (i). The function \(g\) is
bounded on \([0,t_0]\). On \([t_0,t]\), substitute
\(\sigma=|\log(T_*-s)|\), so that \(d\sigma=ds/(T_*-s)\) and
\(\Lambda(s)\,ds=\log\sigma\,d\sigma\). Then
\[
\int_{t_0}^t\Lambda(s)\,ds
=\int_{\sigma_0}^{\tau}\log\sigma\,d\sigma
=\big[\sigma\log\sigma-\sigma\big]_{\sigma_0}^{\tau},
\qquad
\tau:=|\log(T_*-t)|,\ \sigma_0:=|\log(T_*-t_0)|.
\]
Since \(\tau\log\tau-\tau\le\tau\log\tau=\ell(t)\) always, and
\(\tau\log\tau-\tau\ge\frac12\tau\log\tau\) once \(\tau\ge e^2\), we obtain
\(\tfrac12\ell(t)-C\le\int_{t_0}^t\Lambda(s)\,ds\le\ell(t)\) for \(t\) near
\(T_*\). Inserting the upper bound \(g\le C\Lambda\) into
\eqref{eq:ch4-ode-upper}, and using \(\ell(t)\to\infty\), gives (ii). Inserting
the lower bound \(g\ge c\Lambda\) into the first inequality of
\eqref{eq:ch4-ode-lower} gives (iii). 
\end{proof}

Now, applied to \(y=E_0(\varphi)\), with \(g=\norm{\nabla\varphi}_{L^2}^2\) and
\(f=0\) (Eq.(\ref{eq:ch4-damped-energy}) with \eqref{eq:g-upper} and
\eqref{eq:g-lower}), Lemma \ref{Lem:4.2} shows that the energy of
\(\varphi\) is not conserved: under \eqref{eq:g-upper} it
is at most \(c_4\ell(t)\), and under \eqref{eq:g-upper} and \eqref{eq:g-lower} it diverges to \(+\infty\) at
the logarithmic rate \(\ell(t)\), which is nevertheless of lower order than
the kinetic term \(g(t)\sim\Lambda(t)\). This is the input for the estimates
below.


Let \(p=1+4/n\). Define,
for \(r\in[2,\infty]\), the function
\begin{equation}
e(r):=\frac n2\Big(\frac12-\frac1r\Big),
\label{q(r):expon}
\end{equation}
which is affine in \(1/r\), cf. (\ref{qr:Strich}). 
Let \(R_n\) denote the set of exponents \(r\) for
which the Gagliardo--Nirenberg inequality
\(\norm{f}_{L^r}\le C\norm{f}_{L^2}^{1-\theta}\norm{\nabla f}_{L^2}^{\theta}\),
with \(\theta=n\big(\tfrac12-\tfrac1r\big)=2e(r)\), holds on \(H^1(\R^n)\):
\(R_1=[2,\infty]\), \(R_2=[2,\infty)\), \(R_3=[2,6]\), and \(R_4=[2,4]\).
In each dimension \(1\le n\le4\) the set \(R_n\) contains \(p+1=2+4/n\) and
also contains an exponent \(r>p+1\).
If $r=p+1$, the sharp G-N inequality reads
\begin{equation}
 \label{e:sharpGN}   
\norm{f}_{L^{p+1}}^{p+1}\le \frac{p+1}{2\norm{Q}_2^{\frac{4}{n}}}\norm{f}_{L^2}^{\frac{4}{n}}\norm{\nabla f}_{L^2}^{2}\,.
\end{equation}

\begin{theorem} \label{th:Lebesgue}
Let \(u\) be a blowup solution as in part (ii) of Theorem \ref{thm:dnls_V_A_threshhold} with \(p=1+4/n\) and
\(1\le n\le4\). There exist a time \(t_1\in[t_0,T_*)\) and constants
\(c,C>0\) such that for all \(t\in[t_1,T_*)\) the following hold. 
The constants in (ii) and (iii) may depend on
\(r\).
\begin{itemize}
\item[(i)] \(\norm{u(t)}_{L^{p+1}}^{p+1}\le C\,\Lambda(t)\), and \(\norm{u(t)}_{L^{p+1}}^{p+1}\ge c\,\Lambda(t)\).
\[
\norm{u(t)}_{L^{2+4/n}}^{2+4/n}\sim
\frac{\log|\log(T_*-t)|}{T_*-t}\,.
\]
\item[(ii)] (\emph{Lower bounds for large exponents}) 
For every \(r\in(p+1,\infty]\),
\(\norm{u(t)}_{L^r}\ge c\,\Lambda(t)^{e(r)}\). In particular,
\[
\norm{u(t)}_{L^\infty}\ge c\,\Lambda(t)^{n/4}
=c\left(\frac{\log|\log(T_*-t)|}{T_*-t}\right)^{n/4},
\]
and equivalently \(\norm{u(t)}_{L^\infty}\ge c\,\norm{\nabla u(t)}_{L^2}^{n/2}\).
\item[(iii)] (\emph{Bounds in the Gagliardo--Nirenberg range})
For every \(r\in R_n\) with \(r>2\),
\[
\norm{u(t)}_{L^r}\le C\,\Lambda(t)^{e(r)}\ ,
\qquad
\norm{u(t)}_{L^r}\ge c\,\Lambda(t)^{e(r)}\ .
\]
Hence the two-sided bound \(\norm{u(t)}_{L^r}\sim\Lambda(t)^{e(r)}\) holds.
\item[(iv)] (\emph{The one-dimensional case})
If \(n=1\), then \(\infty\in R_1\), and (iii) gives
\[
\norm{u(t)}_{L^\infty}\sim\left(\frac{\log|\log(T_*-t)|}{T_*-t}\right)^{1/4}
\qquad\text{as }t\to T_*\,.
\]
\end{itemize}
\end{theorem}

\begin{proof}
By \eqref{eq:ch4-Lr-equal}, it suffices to prove each statement with
\(\varphi\) in place of \(u\). Write \(y=E_0(\varphi)\).

\emph{Step 1: proof of (i).} By the definition of \(E_0\)
we have \(\norm{\varphi}_{L^{p+1}}^{p+1}=\frac{n+2}{n}\,(g-y)\). For the upper bound,
the sharp G-N inequality
\eqref{e:sharpGN}, applied to \(\varphi(t)\) together with
\(\norm{\varphi(t)}_{L^2}=e^{-at}\norm{u_0}_{L^2}\), gives
\begin{equation}
\norm{\varphi(t)}_{L^{p+1}}^{p+1}
\le\frac{n+2}{n}\Big(\frac{e^{-at}\norm{u_0}_{L^2}}{\norm{Q}_{L^2}}\Big)^{4/n}g(t)
\le\frac{n+2}{n}\Big(\frac{\norm{u_0}_{L^2}}{\norm{Q}_{L^2}}\Big)^{4/n}g(t).
\label{eq:ch4-Lp1-upper}
\end{equation}
With \eqref{eq:g-upper} this is the upper bound in (i). For the lower bound, Lemma \ref{Lem:4.2} (ii) with \eqref{eq:g-upper} gives
\(y\le c_4\ell\), and \eqref{eq:g-lower} gives \(g\ge c\Lambda\), so
by \eqref{eq:ch4-ell-over-Lambda}
\begin{equation}
\norm{\varphi(t)}_{L^{p+1}}^{p+1}\ge\frac{n+2}{2n}\,g(t)
\label{eq:ch4-Lp1-lower}
\end{equation}
on \([t_1,T_*)\) for some $t_1$ in $(t_0,T_*)$.

\emph{Step 2: upper bounds in the Gagliardo--Nirenberg range.} Let
\(r\in R_n\). We obtain by applying the G-N inequality 
and using \(\norm{\varphi}_{L^2}\le\norm{u_0}_{L^2}\) and
\eqref{eq:g-upper},
\[
\norm{\varphi}_{L^r}\le C\,g^{\theta/2}\le C\,\Lambda^{\theta/2}
=C\,\Lambda^{e(r)}\,.
\quad 
\]
This is the upper bound in (iii).
When $n = 1$ and $r = \infty$,
this inequality can be proved using Agmon's inequality
\(\norm{f}_{L^\infty}^2\le\norm{f}_{L^2}\norm{f'}_{L^2}\,\),
hence the upper bound in
(iv) is also obtained.


\emph{Step 3: lower bounds for \(r>p+1\), including \(r=\infty\).} Let
\(r\in(p+1,\infty]\),  and define
\(\alpha\in(0,1)\) by
\(\frac1{p+1}=\frac{1-\alpha}{2}+\frac{\alpha}{r}\). Equivalently,
\(\alpha\big(\tfrac12-\tfrac1r\big)=\tfrac12-\tfrac1{p+1}=\tfrac1{n+2}\).
H\"older's inequality gives
\(\norm{\varphi}_{L^{p+1}}\le\norm{\varphi}_{L^2}^{1-\alpha}\norm{\varphi}_{L^r}^{\alpha}\),
which holds trivially if \(\norm{\varphi}_{L^r}=\infty\). With
\(\norm{\varphi}_{L^2}\le\norm{u_0}_{L^2}\) and (i),
\[
\norm{\varphi}_{L^r}
\ge\Big(\frac{\norm{\varphi}_{L^{p+1}}}{\norm{u_0}_{L^2}^{1-\alpha}}\Big)^{1/\alpha}
\ge c\,\Lambda^{\frac{1}{\alpha(p+1)}}.
\]
Note that \(\frac{1}{\alpha(p+1)}=\frac n2\big(\tfrac12-\tfrac1r\big)=e(r)\).
This proves (ii).

\emph{Step 4: lower bounds for \(2<r<p+1\).} Let \(r\in R_n\) with
\(2<r<p+1\), and fix \(s\in R_n\) with \(s>p+1\). Define \(\beta\in(0,1)\)
by \(\frac1{p+1}=\frac{\beta}{r}+\frac{1-\beta}{s}\). H\"older's inequality
gives \(\norm{\varphi}_{L^{p+1}}\le\norm{\varphi}_{L^r}^{\beta}\norm{\varphi}_{L^s}^{1-\beta}\).
By (i) for the left-hand side and Step 2 for \(\norm{\varphi}_{L^s}\),
\[
\norm{\varphi}_{L^r}
\ge\Big(\frac{\norm{\varphi}_{L^{p+1}}}{\norm{\varphi}_{L^s}^{1-\beta}}\Big)^{1/\beta}
\ge c\,\Lambda^{\frac{e(p+1)-(1-\beta)e(s)}{\beta}}
=c\,\Lambda^{e(r)},
\]
where the last equality holds because \(e(r)\) is affine in \(1/r\), so that
\(\frac1{p+1}=\frac{\beta}{r}+\frac{1-\beta}{s}\) implies
\(e(p+1)=\beta e(r)+(1-\beta)e(s)\). Together with Step 3 for \(r>p+1\) and
(i) for \(r=p+1\), this gives the lower bound in (iii) for every
\(r\in R_n\) with \(r>2\). Combined with Step 2, it proves (iii) and (iv).
\end{proof}

The proof gives slightly more than the statement. Leaving (\ref{eq:g-lower}) alone, the
identity \(\norm{\varphi}_{L^{p+1}}^{p+1}=\frac{n+2}{n}(g-y)\) and
\(y\le c_4\ell\)  show that
\(\norm{\varphi(t)}_{L^{p+1}}^{p+1}\ge\frac{n+2}{n}(g(t)-c_4\ell(t))\). If in
addition \(g(t)/\ell(t)\to\infty\), a condition weaker than (\ref{eq:g-lower}) because
\(\Lambda/\ell\to\infty\), then Steps 3 and 4
give the lower bounds in the form
\(\norm{u(t)}_{L^r}\ge c\,\norm{\nabla u(t)}_{L^2}^{2e(r)}\) for
\(r\in(p+1,\infty]\) and for \(r\in R_n\) with \(2<r<p+1\), with no reference
to \(\Lambda\) at all. The rates in terms of \(\Lambda\) are then obtained by
inserting the log-log law.

\begin{remark}[heuristic interpretation of the exponents]    
\label{Remark:4.5} 
Suppose, formally, that
\(u(t,x)\approx\lambda(t)^{-n/2}Q\big(\frac{x}{\lambda(t)}\big)\) up to a phase
and a translation. Then \(\norm{\nabla u}_{L^2}\approx\lambda\inv\norm{\nabla Q}_{L^2}\),
so that \(\lambda^{-1}\approx\Lambda^{1/2}\), and
\(\norm{u}_{L^r}\approx\norm{Q}_{L^r}\,\lambda^{-n(\frac12-\frac1r)}\approx\Lambda^{e(r)}\),
with \(r=\infty\) giving \(\norm{u}_{L^\infty}\approx\norm{Q}_{L^\infty}\Lambda^{n/4}\).
These are the exponents obtained in Theorem \ref{th:Lebesgue}. 
\end{remark}

\bigskip

\section{Conclusion}
\label{s:conclusion}

The blowup mechanism for singular solutions of evolution PDEs has been a central topic in the study 
of singularity formation along with their limiting behaviors. 
We take up the focusing NLS with an angular momentum and a linear damping term.  We are primarily concerned with 
constructing blowup solutions of the damped RNLS (\ref{eq:dnls_V_A}) with the $\log$-$\log$ blowup speed, which was established in the works of Merle and Rapha\"el.
In doing so, we derive the $\mathcal{G}$-transform, called the generalized Avron-Herbst transform, 
which allows to convert Darwich's solution of the damped free NLS to the damped rotational NLS under a Stark potential.   We observe that, in the presence of the angular momentum and the potential, the profiles of the blowup solutions involve phase rotation and drifting along their trajectories, although they do not change the blowup speed.    
Our study leaves open the question whether the current method is applicable for the nonlinearly damped NLS with a general electromagnetic field, where 
 the damping term can arrest the blowup and exhibit scattering effect.
It is worth noting that numerical results exhibit that the log-log phenomenon occurs for damped NLS system
\cite{fibich2001self,passot2005linear}, 
see also the studies on the blowup rate problems in $L^2$ supercritical regime with a constant or Aharonov-Bohm field \cite{HLZ2021universal,Li25AB}. 
We plan to continue to investigate the persistency of such phenomenon for general class of dissipation-dispersion NLS type models in subsequent 
works. 

\bigskip\medskip

%

\bigskip\medskip

\bibliographystyle{alpha}
\bibliography{myRef2}

@article{Zheng2012a,
	author = {Zheng, Shijun},
	journal = {Contemporary Mathematics, AMS},
	pages = {271-285},
	rss-description = {Abstract
This conference proceeding was published in Contemporary Mathematics: Recent Advances in Harmonic Analysis and Partial Differential Equations
},
booktitle={Recent Advances in Harmonic Analysis and Partial Differential Equations}, 
editor={Andrea R. Nahmod, Christopher D. Sogge, Xiaoyi Zhang, and Shijun Zheng}, 
doi={10.1090/conm/581 isbn: 978-0-8218-9402-6},
url={https://digitalcommons.georgiasouthern.edu/math-sci-facpubs/255},
	title = {Fractional Regularity for Nonlinear Sch{\"o}dinger Equations with Magnetic Fields},
	volume = {581},
	year = {2012}
}

@article{Yajima_1991,
	author = {Yajima, Kenji},
	doi = {10.1007/bf02820459},
	issn = {1565-8538},
	journal = {Journal d'Analyse Math{\'e}matique},
	month = Dec,
	number = {1},
	pages = {29--76},
	publisher = {Springer Science and Business Media LLC},
	title = {Schr{\"o}dinger evolution equations with magnetic fields},
	url = {http://dx.doi.org/10.1007/BF02820459},
	volume = {56},
	year = {1991}
}

@article{Weinstein1983NLS,
  author = {Weinstein, Michael},
  title = {Nonlinear Schr\"{o}dinger equations and sharp interpolation estimates},
  journal = {Communications in Mathematical Physics},
  volume = {87},
  number = {4},
  pages = {567--576},
  year = {1983},
  publisher = {Springer-Verlag},
  doi = {10.1007/BF01215034}
}

@article{Saker24damp,
	article-number = {2975},
	author = {Saker, Taim and Tarulli, Mirko and Venkov, George},
	doi = {10.3390/math12192975},
	issn = {2227-7390},
	journal = {Mathematics},
	number = {19},
	title = {On the Decay in the Energy Space of Solutions to the Damped Magnetic Radial Schr{\"o}dinger Equation with Non-Local Nonlinearities},
	url = {https://www.mdpi.com/2227-7390/12/19/2975},
	volume = {12},
	year = {2024}
	}

@article{ShiWang26Rot-GL,
	author = {Shi, Hui and Shi, Qihong and Wang, Shu},
	journal = {Applied Mathematics \& Optimization},
	number = {1},
	pages = {17},
	title = {Global Dynamics of the Rotating Ginzburg--Landau--Poisson System},
	volume = {95},
	year = {2026}
}

@article{SchuChungHart_1984,
author = {Schuch, D. and Chung, K.-M. and Hartmann, H.},
title = {Nonlinear Schrödinger-type field equation for the description of dissipative systems. II. Frictionally damped motion in a magnetic field},
journal = {International Journal of Quantum Chemistry},
volume = {25},
number = {2},
pages = {391-410},
doi = {https://doi.org/10.1002/qua.560250210},
url = {https://onlinelibrary.wiley.com/doi/abs/10.1002/qua.560250210},
eprint = {https://onlinelibrary.wiley.com/doi/pdf/10.1002/qua.560250210},
year = {1984}
}

@article{Schuch1983,
  author  = {Schuch, D. and Chung, K.-M. and Hartmann, H.},
  title   = {Nonlinear Schr{\"o}dinger-type field equation for the description of dissipative systems. {I}. {D}erivation of the nonlinear field equation and one-dimensional example},
  journal = {Journal of Mathematical Physics},
  year    = {1983},
  month   = {jun},
  volume  = {24},
  number  = {6},
  pages   = {1652--1660},
  doi     = {10.1063/1.525861},
  url     = {https://doi.org/10.1063/1.525861}
}

@article{ichinose2020notes,
  title={Notes on the Cauchy problem for the self-adjoint and non-self-adjoint Schr{\"o}dinger equations with polynomially growing potentials},
  author={Ichinose, Wataru and Aoki, Takayoshi},
  journal={Journal of Pseudo-Differential Operators and Applications},
  volume={11},
  number={2},
  pages={703--731},
  year={2020},
  publisher={Springer}
}

@incollection{Harr07,
  author    = {Harrell, II, Evans M.},
  title     = {Perturbation theory and atomic resonances since {S}chr{\"o}dinger's time},
  booktitle = {Spectral Theory and Mathematical Physics: A Festschrift in Honor of Barry Simon's 60th Birthday},
  series    = {Proceedings of Symposia in Pure Mathematics},
  volume    = {76 (1)},
  pages     = {227--248},
  publisher = {AMS},
  address   = {Providence, RI},
  year      = {2007},
  doi       = {10.1090/pspum/076.1/2310205}
}

@article{GraGre78,
  author  = {Graffi, Sandro and Grecchi, Vincenzo},
  title   = {Resonances in Stark effect and perturbation theory},
  journal = {Communications in Mathematical Physics},
  year    = {1978},
  volume  = {62},
  number  = {1},
  pages   = {83--96},
  doi     = {10.1007/BF01940333}
}

@article{Fetter09rotBEC,
  title = {Rotating trapped Bose-Einstein condensates},
  author = {Fetter, Alexander L.},
  journal = {Rev. Mod. Phys.},
  volume = {81},
  issue = {2},
  pages = {647--691},
  numpages = {0},
  year = {2009},
  month = {May},
  publisher = {American Physical Society},
  doi = {10.1103/RevModPhys.81.647},
  url = {https://link.aps.org/doi/10.1103/RevModPhys.81.647}
}

@article{DeB1991,
    author = {de Bouard, A.},
    title={Nonlinear Schrödinger equations with magnetic fields},
    journal={Differential and Integral Equations},
    Volume={4},
    pages={73–88},
    year = {1991}
}

@article{Crasovan:2000,
  author = {L.-C. Crasovan},
  journal = {Physical Review E},
  number = {1},
  title = {Stable vortex solitons in the two-dimensional Ginzburg-Landau equation},
  volume = {63},
  year = {2000}
}

@book{Cazenave2003,
  author    = {Cazenave, Thierry},
  title     = {Semilinear Schr{\"o}dinger Equations},
  series    = {Courant Lecture Notes in Mathematics},
  volume    = {10},
  year      = {2003},
  publisher = {American Mathematical Society and Courant Institute of Mathematical Sciences, New York University},
  pages     = {xiii+323},
  isbn      = {978-0-8218-3399-5}
}

@misc{BarenghiDonn2001Qvortex-superfluid, 
title = {Quantized vortex dynamics and superfluid turbulence},
author = {Barenghi, C F and Donnelly, R J and Vinen, W F},
abstractNote = {This book is primarily concerned with turbulence in superfluid helium. Quantized vorticity has traditionally generated great interest among physicists but there are now also important engineering applications, such as liquid helium cooling of superconducting magnets. Presently much research is done on the relationship between superfluid turbulence and classical turbulence, as intense turbulence can be generated in liquid helium due to its small kinematic viscosity. There is also a close relationship between superfluid behaviour and quantized vorticity in liquid helium and in atomic Bose-Einstein condensates. Putting special emphasis on the interplay between the different disciplines involved, this readable account of recent research will appeal not only to established researchers but also to newcomers and graduate students wishing to enter the field. (orig.)},
place = {Germany},
year = {2001},
month = {Jul}
}

@article{BaoDuZh06_RBEC_damp,
	author = {Bao, Weizhu and Du, Qiang and Zhang, Yanzhi},
	journal = {SIAM Journal on Applied Mathematics},
	number = {3},
	pages = {758-786},
	title = {Dynamics of Rotating Bose--Einstein Condensates and its Efficient and Accurate Numerical Computation},
	volume = {66},
	year = {2006}}

@article{CarlesNakamura2004,
  author = {Carles, Rémi and Nakamura, Yoshihisa},
  title = {Nonlinear Schr\"odinger equations with Stark potential},
  journal = {Hokkaido Mathematical Journal},
  volume = {33},
  number = {3},
  pages = {719--729},
  year = {2004},
  doi = {10.14492/hokmj/1285851920},
  url = {https://projecteuclid.org/journals/hokkaido-mathematical-journal/volume-33/issue-3/Nonlinear-Schrodinger-equations-with-Stark-potential/10.14492/hokmj/1285851920.full},
  }

@article{Darwich2012Blowup,
  author = {Mohamad Darwich},
  title = {Blow-up for the damped {\(L^2\)-critical} nonlinear Schr\"odinger equation},
  journal = {Advances in Differential Equations},
  volume = {17},
  number = {3--4},
  pages = {337--367},
  year = {2012},
  month = {mar},
  doi = {10.57262/ade/1355703089},
  url = {https://projecteuclid.org/journals/advances-in-differential-equations/volume-17/issue-3_2f_4/Blow-up-for-the-damped-L2-critical-nonlinear-Schr%C3%B6dinger-equation/ade/1355703089.full},
  publisher = {Khayyam Publishing, Inc.},
  subject = {Mathematics, Analysis of PDEs}
}

@article{fibich2001self,
  title     = {Self-focusing on bounded domains},
  author    = {Fibich, Gadi and Merle, Frank},
  journal   = {Physica D: Nonlinear Phenomena},
  volume    = {155},
  number    = {1--2},
  pages     = {132--158},
  year      = {2001},
  publisher = {Elsevier},
  doi       = {10.1016/S0167-2789(01)00249-4}
}

@article{HmidiKeraani2005,
  author  = {Taoufik Hmidi and Sahbi Keraani},
  title  = {Blowup theory for the critical nonlinear Schr\"odinger equations revisited},
  journal = {International Mathematics Research Notices},
  volume = {2005},
  number = {46},
  pages  = {2815--2828},
  year   = {2005},
  doi    = {10.1155/IMRN.2005.2815},
  url    = {https://doi.org/10.1155/IMRN.2005.2815}
}

@inproceedings{Hu2024DampedNLS,
  author    = {Hu, Yi and Lee, Yongki and Zheng, Shijun},
  title     = {Damped Nonlinear Schr{\"o}dinger Equation with Stark Effect},
  booktitle = {Nonlinear and Modern Mathematical Physics -- NMMP 2022},
  series    = {Springer Proceedings in Mathematics \& Statistics},
  volume    = {459},
  pages     = {189--205},
  publisher = {Springer Nature Switzerland AG},
  year      = {2024},
  doi       = {10.1007/978-3-031-59539-4_7},
  address   = {Cham, Switzerland},  
}

@inbook{HLZ2021universal,
  title={Universal Upper Bound on the Blowup Rate of Nonlinear Schr{\"o}dinger Equation with Rotation},
  author={Hu, Yi and Leonard, Christopher and Zheng, Shijun},
  booktitle={Excursions in Harmonic Analysis},
  series={Applied and Numerical Harmonic Analysis},
  volume={6},
  pages={59--76},
  publisher={Springer Nature Switzerland},
  year={2021},
  doi={10.1007/978-3-030-69637-5_4},
  }

@article{Kwong1989Uniqueness,
  author = {Kwong, Man Kam},
  title = {Uniqueness of positive solutions of \({\Delta} u - u + u^p = 0\) in \(\mathbb{R}^n\)},
  journal = {Archive for Rational Mechanics and Analysis},
  volume = {105},
  number = {3},
  pages = {243--266},
  year = {1989},
  doi = {10.1007/bf00251502},
  publisher = {Springer}
}

@article{Li25AB,
	author = {Yuan Li},
	doi = {https://doi.org/10.1016/j.jmaa.2025.129529},
	issn = {0022-247X},
	journal = {Journal of Mathematical Analysis and Applications},
	number = {2},
	pages = {129529},
	title = {Upper bound on the blowup rate of inhomogeneous NLS with Aharonov-Bohm magnetic potential},
	url = {https://www.sciencedirect.com/science/article/pii/S0022247X25003105},
	volume = {549},
	year = {2025}}

@article{Merle1993Duke,
  author = {Merle, Frank},
  title = {Determination of blow-up solutions with minimal mass for nonlinear Schr\"odinger equations with critical power},
  journal = {Duke Math. J.},
  volume = {69},
  number = {2},
  pages = {427--454},
  year = {1993},
  month = {feb},
  doi = {10.1215/S0012-7094-93-06919-0},
  url = {https://projecteuclid.org/journals/duke-mathematical-journal/volume-69/issue-2/Determination-of-blow-up-solutions-with-minimal-mass-for/10.1215/S0012-7094-93-06919-0.short}
}

@article{MerleRaphael2005,
  author = {Frank Merle and Pierre Rapha{\"e}l},
  title = {The blow-up dynamic and upper bound on the blow-up rate for critical nonlinear Schr\"odinger equation},
  journal = {Annals of Mathematics},
  volume = {161},
  number = {1},
  pages = {157--222},
  year = {2005},
  doi = {10.4007/annals.2005.161.157},
  mrnumber = {2150386},
  publisher = {Princeton University Press},
  address = {Princeton, NJ},
}

@article{MerleRaphael2005Profiles,
  author    = {Merle, Frank and Rapha{\"e}l, Pierre},
  title     = {Profiles and Quantization of the Blow Up Mass for Critical Nonlinear {S}chr{\"o}dinger Equation},
  journal   = {Communications in Mathematical Physics},
  year      = {2005},
  volume    = {253},
  number    = {3},
  pages     = {675--704},
  doi       = {10.1007/s00220-004-1198-0}
}

@article{ohta2009remarks,
  author    = {Ohta, Masahito and Todorova, Grozdena},
  title     = {Remarks on global existence and blowup for damped nonlinear {S}chr{\"o}dinger equations},
  journal   = {Discrete and Continuous Dynamical Systems},
  volume    = {23},
  number    = {4},
  pages     = {1313--1325},
  year      = {2009},
  doi       = {10.3934/dcds.2009.23.1313},
  url       = {https://aimsciences.org}
}

@article{passot2005linear,
  title = {Linear versus nonlinear dissipation for critical NLS equation},
  author    = {Passot, Thierry and Sulem, Catherine and Sulem, Pierre-Louis},
  journal   = {Physica D: Nonlinear Phenomena},
  volume    = {203},
  number    = {3--4},
  pages     = {167--184},
  year      = {2005},
  publisher = {Elsevier},
  doi       = {10.1016/j.physd.2005.03.011}
}

@book{tao2006nonlinear,
  author       = {Tao, Terence},
  title        = {Nonlinear Dispersive Equations: Local and Global Analysis},
  series       = {CBMS Regional Conference Series in Mathematics},
  volume       = {106},
  publisher    = {American Mathematical Society},
  address      = {Providence, RI},
  year         = {2006},
  isbn         = {9780821841433},
  pages        = {xv, 373},
  url          = {https://www.ams.org/books/cbms/106/},
  }

@article{AvronHerbst1977,
  author  = {Avron, J. E. and Herbst, I. W.},
  title   = {Spectral and scattering theory of {S}chr{\"o}dinger operators related to the {S}tark effect},
  journal = {Communications in Mathematical Physics},
  year    = {1977},
  volume  = {52},
  number  = {3},
  pages   = {239--254},
  doi     = {10.1007/BF01609485}
}

\end{document}